\documentclass[10pt,a4paper]{amsart}

\usepackage[a4paper,margin=3cm]{geometry}

\usepackage[utf8]{inputenc}
\usepackage[T1]{fontenc}
\usepackage{charter}
\usepackage{eulervm}
\usepackage{xcolor}
\definecolor{color1}{RGB}{128, 0, 20}
\usepackage[pagebackref,colorlinks,linkcolor=color1,citecolor=color1,urlcolor=color1,hypertexnames=false]{hyperref}
\usepackage{enumerate}

\usepackage{amsmath,amsthm,amssymb}
\usepackage[initials]{amsrefs}
\usepackage{tikz,tikz-cd}

\newcommand{\comment}[1]{} 
	
\def\N{\mathbb{N}} 
\def\Z{\mathbb{Z}}

\def\C{\mathbb{C}}

\newcommand{\defeq}{\mathrel{:=}} % per Definition

\newcommand{\cc}{\mathcal{C}_c}

\newcommand{\Sp}{\mathrm{Sp}}
\newcommand{\cA}{\mathcal{A}_{\ell}}
\newcommand{\Gu}{G^{(0)}}

\newcommand{\Or}{\text{Or}}

\DeclareMathOperator{\ho}{ho}
\DeclareMathOperator{\Cat}{Cat}
\DeclareMathOperator{\sset}{sSet}
\DeclareMathOperator{\Fun}{Fun}

\DeclareMathOperator{\ev}{ev}
\DeclareMathOperator{\Alg}{Alg}

\def\topdf{\texorpdfstring}

\numberwithin{equation}{section}

\theoremstyle{plain}
\newtheorem{thm}[equation]{Theorem}
\newtheorem*{thm*}{Theorem}
\newtheorem{thmintro}{Theorem}

\newtheorem{corointro}[thmintro]{Corollary}

\newtheorem{lem}[equation]{Lemma}
\newtheorem{coro}[equation]{Corollary} 
\newtheorem*{coro*}{Corollary}
\newtheorem{prop}[equation]{Proposition}

\theoremstyle{definition}

\newtheorem{defn}[equation]{Definition} 
\newtheorem*{defn*}{Definition}
\newtheorem*{quest*}{Question}
\newtheorem{ex}[equation]{Example}

\newtheorem{rmk}[equation]{Remark}
\newtheorem{cons}[equation]{Construction}

\theoremstyle{remark} 
\newtheorem*{ack}{Acknowledgements}

\author{Valentín Nico}
\email{vnico@dm.uba.ar}
\address{Departamento de Matem\'atica/IMAS\\ Facultad de Ciencias Exactas y Naturales\\ Universidad de Buenos Aires\\ Ciudad Universitaria \\ (1428) Buenos Aires}

\subjclass[2020]{}

\title{Algebraic bivariant $K$-theory for groups acting on trees}

\begin{document}
	
	\begin{abstract}
		For every group action on an oriented tree, we construct a distinguished triangle in equivariant algebraic bivariant $K$-theory, which in particular gives rise to a long exact sequence of Weibel's homotopy $K$-theory groups for the crossed product analogous to that of Pimsner in the $C^*$-algebraic setting. As an application of the distinguished triangle, we show that if $G$ is a group acting on a tree and its stabilizers satisfy the homotopy $K$-theory isomorphism conjecture with coefficients in an arbitrary $G$-algebra, then $G$ itself satisfies the conjecture. This recovers a result due to Bartels and Lück. Finally, we place our results within the framework of discretization for ample groupoids: we show that homotopy $K$-theory and groupoid homology satisfy discretization for translation groupoids arising from group actions on oriented trees.
	\end{abstract}
	
	\maketitle
	\setcounter{tocdepth}{1} % Only up to section-level in TOC, no subsection
	\tableofcontents
	
	\section{Introduction}
	
	The aim of this article is to study actions of groups on trees within the framework of equivariant algebraic $kk$-theory. Throughout the paper, we let $\ell$ be a commutative unital ring, $\Alg_{\ell}$ the category of $\ell$-algebras, $G$ a discrete group and $(X^1,X^0,s,t)$ an oriented tree endowed with a $G$-action. For a given $G$-set $X$, we denote by $\ell^{(X)}$ the $G$-algebra of finitely supported functions $X \to \ell$.
	
	\medskip
	
	In the context of operator algebras, actions of groups on trees have been extensively studied from a $K$-theoretic perspective. In \cite{JulgValette1985}, Julg and Valette proved that groups acting on trees with amenable vertex stabilizers are $K$-amenable. Subsequently, Pimsner used equivariant Kasparov $KK$-theory in \cite{pimsner1986kk} to obtain exact sequences relating the $K$-theory of crossed products by groups acting on trees to that of crossed products by their vertex and edge stabilizers, thereby generalizing earlier results of Pimsner and Voiculescu \cite{pimsner1982k} for free groups.
	
	\medskip
	
	Algebraic bivariant $K$-theory $kk$, introduced by Cortiñas and Thom \cite{cortinas2006bivariant} as an algebraic analogue of Kasparov $KK$-theory and extended to the equivariant setting by Ellis \cite{ellis2014equivariant}, provides a natural framework to mimic the techniques employed by Pimsner in the $C^*$-algebraic setting. The main result of this paper is understood in terms of the triangulated structure of the category $kk^G$:
	
	\begin{thmintro}[\ref{thm:triangle}]\label{thmintro:triangle}
		There is a distinguished triangle in $kk^G$ of the form
		\[
		\ell^{(X^1)} \to \ell^{(X^0)} \to \ell.
		\]
	\end{thmintro}
	
	Upon tensoring with any $G$-algebra $B$ and taking the crossed product by $G$, one obtains an algebraic long exact sequence in Weibel's homotopy $K$-theory \cite{weibel1989homotopy}, described in Theorem \ref{thm:long-exact-seq-KH}:
	\[
	\cdots \to \bigoplus_{e \in X^1/G} KH_n(B \rtimes G_{e}) \to \bigoplus_{v \in X^0/G} KH_n(B \rtimes G_{v}) \to KH_n(B \rtimes G) \to \cdots
	\]

	When applied to a free group acting on its Cayley graph, this long exact sequence recovers the fundamental theorem of homotopy $K$-theory:
	
	\begin{corointro}[\ref{coro:cayley}]\label{corointro:cayley}
		Let $S$ be a set, $F(S)$ the free group on $S$ and $B$ an $\ell$-algebra. We have that
		\[
		KH_n(B[F(S)]) \cong KH_n(B) \oplus \bigoplus_{s \in S} KH_{n-1}(B).
		\]
	\end{corointro}
	
	The $kk^G$-theoretic result has applications to the $KH$-isomorphism conjecture, which is an analogue of the Farrell-Jones conjecture for homotopy $K$-theory. The conjecture asserts that for a given family of subgroups $\mathcal{F}$ closed under conjugation and inclusion of subgroups, the \emph{assembly map} 
	\[
	H^G_*(\mathcal{E}(G,\mathcal{F}),\mathbf{KH}_\ell) \to KH_*(\ell[G])
	\]
	is an isomorphism. Here, $\mathcal{E}(G,\mathcal{F})$ is the classifying space \cite{davis1998spaces} associated to the family $\mathcal{F}$, and the left hand side is a homology theory described in Subsection \ref{subsec:assembly}. Bartels and Lück proved in \cite{bartels2006isomorphism} that groups acting on trees with stabilizers satisfying the conjecture also satisfy the conjecture. In \cites{cortinas2014isomorphism,ellis2024algebraic}, the authors study a stronger version of this conjecture with coefficients in an arbitrary $G$-algebra. The existence of our distinguished triangle allows us to extend the results due to Bartels and Lück to this stronger version:
	
	\begin{thmintro}[\ref{thm:inheritance}]\label{thmintro:inheritance}
		Let $G$ be a group acting on a tree and $\mathcal{F}$ be a family of subgroups closed under inclusions and conjugation that contains the vertex and edge stabilizers. For any $G$-algebra $B$, the assembly map
		\[
		\mathcal{A}^B_{\mathcal{F}} \colon H^G(\mathcal{E}(G,\mathcal{F}),\mathbf{KH}_B) \to \mathbf{KH}(B \rtimes G)
		\]
		is a weak equivalence.
	\end{thmintro}

	Let us briefly go over the construction of the distinguished triangle of Theorem \ref{thmintro:triangle}. We consider a locally compact, Hausdorff, totally disconnected space $\overline{X^1} \defeq X^1 \sqcup \{\infty\}$, whose topology takes into account the orientation of the tree and we let  $\cc(\overline{X^1})$ be the $G$-algebra of continuous, compactly supported functions with values in $\ell$. With this setup in place, there is an extension of $G$-algebras
	\[
	\ell^{(X^1)} \xrightarrow{i} \cc(\overline{X^1}) \xrightarrow{\text{ev}_{\infty}} \ell.
	\]
	 The functor $j_G \colon \Alg_G \to kk^G$ of \cite{ellis2014equivariant} is an excisive homology theory (see Definition \ref{def:excisive-hom}), so this extension gives rise to a distinguished triangle in $kk^G$. Since the neighborhoods of $\infty \in \overline{X^1}$ are generated by a particular subbasis of compact open subspaces $\{\to p\}_{p \in X^0}$, there is a map
	\begin{align*}
		\theta \colon \ell^{(X^0)} &\to M_{X^0}(\cc(\overline{X^1})), \\
						\epsilon_p &\mapsto \epsilon_{p,p} \chi_{\to p}
	\end{align*}
	 which is the algebraic analogue of \cite{pimsner1986kk}*{Definition 6} and is related to \cite{cortinas2026discretisation}*{(3.5)}. The main technical point of this article is to prove that the preceding map is a $kk^G$-equivalence:
	\begin{thmintro}[\ref{thm:main}] \label{thmintro:main}
		The map $\theta \colon \ell^{(X^0)} \to M_{X^0}(\cc(\overline{X^1}))$ is a $kk^G$-equivalence.
	\end{thmintro}
	
	Theorem \ref{thmintro:main} now allows us to replace the middle term of the previous extension by a $G$-algebra $\ell^{(X^0)}$ arising from $X^0$, which is a discrete space. This strategy of \emph{discretization} appears in previous results of algebraic $kk$-theory (e.g. \cite{cortinas2021algebraic}*{Theorem 4.2}) and can be understood in a more general framework as we shall now discuss.
	
	\medskip
	
	The idea of discretization is formulated in the framework of ample groupoids, that is, étale groupoids whose unit space is locally compact, Hausdorff and totally disconnected. The input data for a discretization problem consist of an ample groupoid $G$, a discrete groupoid $G_d$, a proper étale correspondence $\Omega \colon G_d \to G$, which is a particular kind of morphism between ample groupoids, and a homological invariant $\mathcal{H}$ defined on a subcategory of the category of ample groupoids and groupoid correspondences \cite{antunes2021bicategory} containing $\Omega$. We say that $\mathcal{H}$ \emph{satisfies discretization} if the induced morphism $\mathcal{H}(\Omega)$ is an equivalence. The computational interest of establishing discretization lies in the fact that every discrete groupoid is Morita equivalent \cite{clark2015equivalent} to a disjoint union of groups, reducing the computation of $\mathcal{H}(G)$ to that of the invariant on groups.
	
	\medskip
		
	The \emph{discretization program} was first developed in the context of the $K$-theory of $C^*$-algebras \cites{cuntz2013k,cuntz2015k,li2022k,li2026discretisation,miller2025isomorphisms}, originally motivated by the computation of topological $K$-theory of certain semigroup $C^*$-algebras. In particular, discretization was deduced as a consequence of isomorphism conjectures, such as the Baum-Connes conjecture. More recently, significant progress has been made on its algebraic analogue \cites{arnone2026homology,cortinas2026discretisation} without relying on the corresponding isomorphism conjectures. Our results in the present work likewise do not rely on any isomorphism conjecture.
	
	\medskip
	
	Some examples of homological invariants relevant to the discretization problem are algebraic (homotopy) $K$-theory and groupoid homology. In this setting, a suitable conclusion of our work is the following: Theorem \ref{thmintro:main} shows that homotopy $K$-theory satisfies discretization for a group acting on a tree. Using this perspective and the techniques of \cite{li2026discretisation}, we also prove in Theorem \ref{thm:disc-homology} that groupoid homology satisfies discretization. This provides, by decomposing into orbits, a new interpretation of Serre's long exact sequence in group homology for trees as a discretization result:
	
	\begin{corointro}[\ref{coro:serre}, cf. \cite{Serre1980trees}]\label{corointro:serre}
		If a group acts on an oriented tree, we have a long exact sequence
		\[
		\cdots \to \bigoplus_{[x] \in X^1/G} H_n(G_x) \to \bigoplus_{[y] \in X^0/G} H_n(G_y) \to H_n(G) \to \cdots
		\]
	\end{corointro}
	
	Until now, discretization has been formulated in the literature only for actions of inverse semigroups on locally finite weak semilattices \cites{cortinas2026discretisation,li2026discretisation}. As discussed in Subsection \ref{subsec:common-framework}, the case of groups acting on oriented trees is independent from the semilattice setting, although the two frameworks coincide for trees arising from semilattices, such as the integers with minimum (see Example \ref{ex:integers}). A natural direction of research is to identify a suitable class of ample groupoids that contains both explored examples and provides a common framework for the discretization problem.
	
	\medskip
	
	The rest of the article is organized as follows. In Section \ref{sec:background}, we introduce preliminary notions of oriented trees, equivariant algebraic bivariant $K$-theory and assembly maps. In particular, Subsection \ref{subsec:oriented-trees} introduces the space $\overline{X^1}$ and its associated $G$-algebra extension; Subsection \ref{subsec:kkG} recalls the notions of algebraic homotopy invariance, $G$-stability and excision that characterize the triangulated category $kk^G$; Subsection \ref{subsec:quasiHom} proves a lemma regarding quasi-homomorphism classes that will be used repeatedly throughout the article; and, finally, Subsection \ref{subsec:assembly} shows that the left-hand side of the $KH$-isomorphism conjecture is natural with respect to all $kk^G$ maps. In Section \ref{sec:JV}, we adapt to the algebraic setup some operators introduced by Julg-Valette in the $C^*$-algebraic setup to represent the $\gamma$-element in $KK^G(\C,\C)$. In Section \ref{sec:triangle}, we prove that the map $\theta$ of Theorem \ref{thmintro:main} is a $kk^G$-equivalence, and use this to deduce the existence of the triangle of Theorem \ref{thmintro:triangle}. In order to define the inverse of the discretization map $\theta$, we make extensive use of constructions adapted from \cite{pimsner1986kk}*{Section 3} and, to prove that both maps are inverse to each other, of Julg-Valette's machinery. In Section \ref{sec:ap}, we use the distinguished triangle to deduce Theorem \ref{thmintro:inheritance} and Corollary \ref{corointro:cayley}. Finally, in Section \ref{sec:disc}, we discuss the discretization problem and the proofs of discretization for homotopy $K$-theory and groupoid homology, from which we deduce Corollary \ref{corointro:serre}. The paper concludes with Appendix \ref{ap:corner-inclusion}, where we adapt to the equivariant setup a computation in \cite{cortinas2021algebraic} that gives representatives for the corner inclusions of some particular $G$-algebras.
	
	\medskip
	
	\begin{ack}
		Primarily, I would like to acknowledge my PhD advisor, Guillermo Cortiñas, for suggesting this question and for his valuable ideas on tackling the computational aspects of this article. Thanks to Martín Blufstein for showing interest in this work and for suggesting potential generalizations. I am also grateful for several fruitful conversations I had with Guido Arnone and Lucas de Amorin during the writing stage. Lastly, thanks to Xin Li, who brought me the idea of studying discretization for groupoid homology in this setup, and who was my host for a research stay, during which most of this project took place. This research was supported by a CONICET doctoral fellowship and partially supported by grants PIP 11220250100969CO from CONICET and UBACyT 20020220300206BA from UBA.
	\end{ack}
	
	\section{Background: trees, \topdf{$kk$}{kk}-theory and assembly maps}\label{sec:background}
	
	\subsection{Oriented trees}\label{subsec:oriented-trees}
	
	Let us introduce some preliminary notions of trees. We briefly follow the exposition of \cite{pimsner1986kk} but we refer to \cite{Serre1980trees} for a complete exposition.
	
	\begin{defn}
		We call a connected, acyclic, directed graph $(X^1, X^0,s,t)$ an \emph{oriented tree}, where $X^1$ denotes the set of edges, $X^0$ denotes the set of vertices and $s,t \colon X^1 \to X^0$ denote, respectively, the source and target maps.
	\end{defn}
	
	We will frequently use $e \in X^1$ for edges and $p \in X^0$ for vertices. When necessary, $O \in X^0$ will denote a fixed vertex. In any tree, there exists a unique shortest path between any two vertices, called a \emph{geodesic}:
	
	\begin{defn}
	For a pair of vertices $p,q \in X^0$ we denote by $[p,q] \subseteq X^0$ the unique (non-oriented) geodesic joining $p$ and $q$. Moreover, denote by $d(p,q)$ the number of edges lying in $[p,q]$. 
	\end{defn}
	
	\begin{defn}
		We denote by $X^{\text{op}}$ the tree with the same vertices and edges as $X$ but reversed orientation. In particular, for any $e \in X^1 \sqcup (X^{\text{op}})^1$, we denote by $\overline{e} \in  X^1 \sqcup (X^{\text{op}})^1$ the edge with opposite orientation. Moreover, set
		\[
		|e| \defeq \begin{cases}
			e & \text{if } e \in X^1 \\
			\overline{e} & \text{if } e \in (X^{\text{op}})^1
		\end{cases}
		\]
	\end{defn}
	
	The following definition was introduced by Julg-Valette in \cite{JulgValette1985}.
	
	\begin{defn}
		For every $p \in X^0$ there is a function $p \colon X^0 \setminus \{p\} \to X^1 \sqcup (X^{\text{op}})^1$ that assigns to each $q \neq p$ the only edge $p(q)$ satisfying:
		\begin{enumerate}
			\item $s(p(q)) = q$;
			\item $t(p(q))$ belongs to the unique geodesic $[p,q]$ joining $p$ and $q$.
		\end{enumerate}
		Denote by
		\[
		X^1_p \defeq \text{im}(p) \cap X^1
		\]
		the set of edges of $X$ that \emph{point to} $p$.
	\end{defn}
	
	The following lemmas are essentially attributed to \cite{JulgValette1985} but can be found in \cite{pimsner1986kk}:
	
	\begin{lem}[Lemma 1 \cite{pimsner1986kk}] \label{lem-pimsner-bijection}
		For any $p \in X^0$ the map $|p| \colon X^0 \setminus \{p\} \to X^1$ is a bijection.
	\end{lem}
	
	\begin{lem}[Lemma 2 \cite{pimsner1986kk}] \label{lem-pimsner}
		If $p,q \in X^0$, then $X^1_p$ and $X^1_q$ differ by a finite set of edges lying in the geodesic $[p,q]$.
	\end{lem}
	
	We complement both of the preceding lemmas with the following one, which will prove useful.
	
		\begin{lem}\label{lem:source-target-decom}
		For any $e \in X^1$ we have
		\[
		X^1_{t(e)} = X_{s(e)}^1 \sqcup \{e\}.
		\]
	\end{lem}
	
	\begin{proof}
		It is clear that $X^1_{s(e)} \cup \{e\} \subseteq X^1_{t(e)}$. Furthermore, $e \notin X^1_{s(e)}$ because the tree has no cycles. If $f \in X^1_{t(e)}$ is any edge then $f$ belongs to the geodesic joining $s(f)$ and $t(e)$. Moreover, if that geodesic ends in $e$ then it is clear that $f \in X^1_{s(e)} \sqcup \{e\}$. Otherwise, the geodesic $[s(f),s(e)]$ necessarily is the concatenation of $[s(f),t(e)]$ and $\{e\}$ because the tree is acyclic. In any case, $f \in X^1_{s(e)} \sqcup \{e\}$, which ends the proof.
	\end{proof}
	
	The main idea will be to define a topological space, inspired by the bijection of Lemma \ref{lem-pimsner-bijection}, that encodes the geometry of the tree.
	
	\begin{cons}
		Consider the space $\overline{X^1} \defeq X^1 \cup \{ \infty\}$ with the topology generated by: the discrete topology on $X^1$; and
		\[
		\beta \defeq \{X^1_p \cup \{\infty\}: p \in X^0\}
		\]
		as the neighborhoods of $\infty$. For $p \in X^0$, we denote by $\to p \defeq X^1_p \cup \{\infty\}.$
	\end{cons}

	This space is \emph{generalized Boolean}:

	\begin{prop} \label{prop:Xbar-stone}
		The space $\overline{X^1}$ is locally compact, Hausdorff and totally disconnected. Furthermore, $\beta$ is a sub-basis of compact open sets of $\infty$.
	\end{prop}
	
	\begin{proof}
		To see that $\overline{X^1}$ is Hausdorff, it suffices to check that we can disjoint $\infty$ from $e \in X^1$. This is equivalent to showing that there exists a vertex $p \in X^0$ such that $e \notin X_p^1$. For that, we can take $p = s(e)$ and, since that tree has no cycles, $e \notin \text{Im}(P)$. We now check that $\beta$ is a sub-basis of compact-open subsets. By definition the neighborhoods are open. Set $\{U_i\}_{i \in I}$ to be a covering by open sets of $X^1_p \cup \{\infty\}$ and let us show that there is a finite subcovering. Let $i_0 \in I$ such that $\infty \in U_{i_0}$ and $q_1,\cdots q_n \in X^0$ such that
		\[
		\infty \in \bigcap_{k=1}^n X^1_{q_k} \subseteq U_{i_0}.
		\]
		Lemma \ref{lem-pimsner} says that the sets $X^1_p$ and $\bigcap_{k=1}^n X_{q_k}^1$ differ by a finite set of elements and therefore there are finitely many edges of $X^1_p$ that are not in $U_{i_0}$. Each of those finite elements belongs to some open subset of the covering and therefore we can extract a finite subcovering of $X^1_p \cup \{\infty\}$. This concludes that $X^1_p \cup \{\infty\}$ is compact-open and therefore the proof of the proposition.
	\end{proof}
	
	If $Z$ is any generalized Boolean space, one can consider $\cc(Z,\ell)$ the $\ell$-algebra of continuous compactly supported functions $Z \to \ell$, with $\ell$ a commutative unital discrete ring. We will tipically write $\cc(Z) \defeq \cc(Z,\ell)$. This $\ell$-module is generated by the characteristic functions of its compact-open subspaces. This object will be our main focus in light of the following lemma:
	
	\begin{lem}
		There is an extension of $\ell$-algebras
		\[
		\ell^{(X^1)} \xrightarrow{i} \cc(\overline{X^1}) \xrightarrow{\text{ev}_{\infty}} \ell
		\]
		where $i$ denotes the inclusion and $\text{ev}_{\infty}$ the evaluation map.
	\end{lem}
	
	\begin{proof}
		It follows from the general fact \cite{arnone2026homology}*{Lemma 2.3.7} that a closed subspace of a generalized Boolean space induces a short exact sequence Indeed, apply that result to $\{ \infty\} \hookrightarrow \overline{X^1}$.
	\end{proof}
	
	Let us give a more concrete description of the $\ell$-algebra $\cc(\overline{X^1})$.
	
	\begin{prop} \label{prop:generators-cc}
		As $\ell$-modules, we have that
		\[
		\cc(\overline{X^1}) = \ell^{(X^1)} + \text{span}_{\ell} \langle \chi_{\to p} : p \in X^0 \rangle.
		\]
	\end{prop}
	
	\begin{proof}
		Given that $X^1 \hookrightarrow \overline{X^1}$ is an open embedding, we have that $\cc(X^1) \subseteq \cc(\overline{X^1})$ via extension by zero. Proposition \ref{prop:Xbar-stone} says that for each $p \in X^0$ we have that $\chi_{\to p}\in \cc(\overline{X^1})$, as it is the characteristic function of a compact open set. Let $\chi_K$ be the characteristic function of a compact open subset $K \subseteq \overline{X^1}$. If $\infty \notin K$ then $K$ is finite and so $\chi_K \in \ell^{(X^1)}$. If $\infty \in K$, then there exists $q_1,\cdots, q_n \in X^0$ such that $\infty \in \bigcap_{k=1}^n X_{q_k}^1 \subseteq K.$
		One checks that $(\chi_K - \chi_{\to q_1}) \in \ell^{(X^1)}$ since the support does not contain $\infty$ and is therefore finite, which concludes the proof.
	\end{proof}
	
	\begin{rmk}\label{rmk:cc-generators}
		Fix a vertex $O \in X^0$. The preceding proposition and the fact that $(\chi_{\to O} - \chi_{\to p}) \in \ell^{(X^1)}$ for any $p \in X^0$ imply that any $f \in \cc(\overline{X^1})$ can be written as $h + f(\infty)\chi_{\to O}$, where $h \in \ell^{(X^1)}$. 
	\end{rmk}
	
	We are primarily interested in group actions that preserve the orientation of the tree.
	
	\begin{defn}
		We say that a group $G$ acts on an oriented tree $X$ if $G$ acts on $X^1$ and $X^0$ in such a way that $s,t \colon X^1 \to X^0$ are $G$-equivariant maps.
	\end{defn}
	
	\begin{rmk}
		If $G$ acts on $X$ then $G$ maps geodesics to geodesics. Moreover, $G$ also acts on $X^\text{op}$ and the maps $y \to \overline{y}$ and $y \to |y|$ are $G$-equivariant, which implies that $g \cdot X^1_p = X^1_{g \cdot p}$.
	\end{rmk}
	
	The previous remark lets us define a structure of $G$-space in $\overline{X^1}$, compatible with the orientation.
	
	\begin{rmk}
		The $G$ action in $X$ extends to $\overline{X^1}$ via $g \cdot \infty \defeq \infty$. Moreover, for every $g \in G$ and $p \in X^{0}$ we have $g \cdot \chi_{\to p} = \chi_{\to g \cdot p}$. 
	\end{rmk}
	
	From now on, we will assume that any action of a group on a tree respects the orientation.
	
	\begin{rmk} \label{rmk:non-oriented-action}
		Suppose that $G$ acts on any tree without orientation. By means of a barycentric subdivision, it is possible to construct a new tree on which $G$ acts without inversions, in which case it is possible to construct a $G$-invariant orientation.
	\end{rmk}

	\subsection{$G$-algebras and algebraic kk-theory} \label{subsec:kkG}
	
	Recall that a \emph{$G$-algebra} is an $\ell$-algebra $B$ together with a $G$-action by algebra homomorphisms. We shall denote the category of $G$-algebras and $G$-equivariant maps by $\Alg_G$. Notice that we do not require $G$-algebras to be unital unless explicitly stated, in which case the $G$-action is given by unital automorphisms. Let us briefly mention some relevant examples:
	
	\begin{ex}
		If $X$ is any $G$-set, there is a $G$-algebra $\ell^{(X)}$, equipped with pointwise multiplication and the induced $G$-action.
	\end{ex}
	
	\begin{ex}
		The tensor product of any two $G$-algebras becomes a $G$-algebra when equipped with the diagonal action. In particular, if $B$ is a $G$-algebra and $X$ is any $G$-set, then we can regard $B^{(X)} = B \otimes_{\ell} \ell^{(X)}$ and $B[t] \defeq B \otimes_{\ell} \ell[t]$ as $G$-algebras.
	\end{ex}
			
	\begin{ex}
		If $G$ acts on an oriented tree $X$, $\cc(\overline{X^1})$ is a $G$-algebra with pointwise multiplication.
	\end{ex}
	
	We now turn to a more sofisticated example:
	
	\begin{defn}\label{def:wagoner-cone}
		Given a $G$-set $X$, the \emph{Wagoner cone} \cite{wagoner1972delooping} is given by
		\[
		\Gamma_X = \{f \colon X \times X \to \ell \mid \forall x \in X \: \: |\text{supp }f(x,\text{-})| ,|\text{supp }f(\text{-},x)|< \infty\} \subseteq \text{End}_{\ell}(\ell^{(X)})
		\]
		the unital $G$-algebra of matrices whose rows and columns have finite support. For any $G$-algebra $A$, denote by $\Gamma_X(A) = \Gamma_X \otimes_{\ell} A$, the $G$-algebra of $X$-matrices whose rows and columns have finite support.
	\end{defn}
	
	\begin{rmk}
		The algebra $\Gamma_X$ contains the $X$-indexed matrices $M_X$ as a $G$-invariant bilateral ideal.
	\end{rmk}
	
	We will now recall the properties of $kk^G$, constructed in \cite{ellis2014equivariant}, which constitutes an equivariant version of algebraic bivariant $K$-theory defined by Cortiñas and Thom in \cite{cortinas2006bivariant}. To that end, let us introduce some preliminary concepts:
	
	\begin{defn}[Homotopy invariance]
		A functor $F \colon \Alg_G \to \mathcal{C}$ is \emph{homotopy invariant} if, for any $G$-algebra $B$, it maps $B \hookrightarrow B[t]$ to an isomorphism. 
	\end{defn}
	
	An elementary homotopy between two maps $f,g \colon A \to B$ is a $G$-algebra map $H \colon A \to B[t]$ such that $\text{ev}_0 \circ H = f$ and $\text{ev}_1 \circ H = g$. Moreover, two algebra maps $f \sim g$ are said to be \emph{homotopic} if they are connected by a chain of elementary homotopies. This notion gives an equivalent picture of homotopy invariance. Indeed, a functor is homotopy invariant if and only if it maps homotopic morphisms to equal morphisms (see \cite{cortinas2006bivariant}).
	
	\begin{defn}[$G$-stability]
		A functor $F \colon \Alg_G \to \mathcal{C}$ is \emph{$G$-stable} if, for every pair of $G$-sets $X,Y$ whose cardinality is less than or equal to that of $G \sqcup \N$, it maps $M_{X} \hookrightarrow M_{X \sqcup Y}$ to an isomorphism.
	\end{defn}
	
	See \cite{arnone2023graded} for equivalent formulations of $G$-stability.
	
	\begin{rmk}
		For any $G$-algebra $B$, there is a zig-zag
		\[
		B \hookrightarrow M_{G \sqcup \{*\}} B\hookleftarrow M_GB
		\]
		which is inverted for any $G$-stable functor $F \colon \Alg_G \to \mathcal{C}$. We shall denote by \emph{corner inclusion} the distinguished natural equivalence $F(B) \xrightarrow{\simeq_{\mathcal{C}}} F(M_G(B))$.	
	\end{rmk}
	
	Recall that an extension of $G$-algebras is a short exact sequence $A \xrightarrow{i} B \xrightarrow{p} C$ such that $p$ admits a linear section. We denote by $\mathcal{E}$ the class of all extensions.
	
	\begin{ex}
		There is an extension of $G$-algebras
		\[
		\ell^{(X^1)} \xrightarrow{i} \cc(\overline{X^1}) \xrightarrow{\text{ev}_{\infty}} \ell
		\]
	\end{ex}
	
	\begin{defn}[Excisive homology theory]\label{def:excisive-hom}
		A functor $F \colon \Alg_G \to \mathcal{T}$ into a triangulated category $\mathcal{T}$ is said to be a \emph{excisive homology theory} if it comes equipped with a collection of maps $\{\partial_E \colon \Omega(F(C)) \to F(A)\}_{E \in \mathcal{E}}$ compatible with morphisms of extensions (\cite{cortinas2006bivariant}*{Section 6.6}) such that for any extension $E \in \mathcal{E}$ there is a distinguished triangle in $\mathcal{T}$
		\[
		\Omega F(C) \xrightarrow{\partial_E} F(A) \to F(B) \to F(C).
		\]
	\end{defn}
	
	The following remark will be useful later on:
	
	\begin{rmk}\label{rmk:modelcats}
		If $\mathcal{M}$ is a pointed stable model category then $\ho(\mathcal{M})$ is canonically triangulated and any functor $F \colon \Alg_G \to \mathcal{M}$ mapping extensions to homotopy fiber sequences can be promoted into a homology theory $F \colon \Alg_G \to \mathcal{M} \to \ho(\mathcal{M})$ with boundary
		\[
		\Omega F(C) \to \text{hofiber}(F(B) \to F(C)) \simeq F(A),
		\]
		for any extension $A \to B \to C$.
	\end{rmk}
	
	\begin{ex}
		Weibel's homotopy $K$-theory \cite{weibel1989homotopy} $\mathbf{KH} \colon \Alg_{\ell} \to \Sp$ is homotopy invariant, matricially stable and maps extensions to homotopy fiber sequences.
	\end{ex}
	
	The main result in \cite{ellis2014equivariant} constructs a triangulated category $kk^G$ with a functor $j_G \colon \Alg_G \to kk^G$ that is universal among all homotopy invariant, $G$-stable and excisive homology theories. As the following remark shows, there is a functor from $kk^G$ into the non-equivariant $kk$, which is relevant since the latter one represents homotopy $K$-theory.
	
	\begin{rmk} Consider the functor $- \rtimes G \colon \Alg_G \to \Alg_{\ell}$ which in objects is given by $B \mapsto B \rtimes G$, the algebraic crossed product. The composition $\Alg_G \xrightarrow{- \rtimes G} \Alg_{\ell} \xrightarrow{j} kk$ is a homotopy invariant, $G$-stable excisive homology theory. Therefore, it \emph{descends} to a functor $- \rtimes G \colon kk^G \to kk$.
	\end{rmk}
	
	\subsection{Quasi-homomorphisms and equivariant conjugation} \label{subsec:quasiHom}
	
	There is not an analogue of Kasparov cycles for algebraic $kk^G$ so the following constitutes a tool to define classes in $kk^G$-groups.
	
	\begin{defn}
		Given $A,D$ two $G$-algebras and $B \lhd D$ a $G$-invariant ideal, a quasi-homomorphism $(f,g) \colon A \to D \rhd B$ is a pair of $G$-algebra maps $f,g \colon A \to D$ such that $f(a) - g(a) \in B$ for any $a \in A$.
	\end{defn}
	
	We recall some of its basic properties that we shall inadvertently use throughout the article:
		
	\begin{prop}[\cite{cuntz2007topological}*{Proposition 3.3}]
		Let $X \colon \Alg_G \to \mathcal{T}$ be an excisive homology theory and $(f,g) \colon A \to D \rhd B$ be a quasi-homomorphism, then there is an induced map
		\[
		X(f,g) \colon X(A) \to X(B)
		\]
		which satisfies the following naturality conditions:
		\begin{enumerate}
			\item $X(f,0) = X(f)$, $X(f,g) = -X(g,f)$ and $X(f,f) = 0$
			\item If $(f_1,g_1),(f_2,g_2) \colon A \to D \rhd B$ are quasi-homomorphisms with $f_1 \bot f_2$ and $g_1 \bot g_2$ then $(f_1 + f_2,g_1 + g_2)$ is a quasi-homomorphism and
			\[
			X(f_1 + f_2,g_1 + g_2) = X(f_1,g_1) + X(f_2,g_2).
			\]
			\item If $\alpha \colon C \to A$ is a $G$-algebra homomorphism, then
			\[
			X(f \alpha, g\alpha) = X(f,g) X(\alpha).
			\]
			\item If $\beta \colon D \to D'$ is a $G$-algebra homomorphism that maps $B$ into an ideal $B' \lhd D'$ then
			\[
			X(\beta f, \beta g) = X(\beta|_B)X(f,g)
			\]
			\item If $X$ is homotopy invariant and $(H^+,H^-) \colon A \to D[t] \rhd B[t]$ is a quasi-homomorphisms connecting $(f^+,f^-)$ and $(g^+,g^-)$ then
			\[
			X(f^+,f^-) = X(g^+,g^-).
			\]
		\end{enumerate}
	\end{prop}

	We now see how to use maps satisfying a cocycle condition to construct $G$-algebra maps:
	
		\begin{cons}\label{cons:1-cocycle}
		Let $A$ be a $G$-algebra, $R$ a unital $G$-algebra and $\omega \colon G \to R^\times$ be a (right) multiplicative $1$-cocycle:
		\[
		\omega_{gh} = (g\cdot \omega_h)\omega_g.
		\]
		We say that an $\ell$-algebra map $\phi \colon A  \to R$ is \emph{compatible} with $\omega$ if $\phi(ga) = \omega_g^{-1} (g \cdot \phi(a)) \omega_g$. In this case, there is a $G$-algebra map $\phi_{\omega} \colon M_GA \to M_GR$ given by
		\[
		\phi_{\omega}(\epsilon_{g,h} a) \defeq \epsilon_{g,h} \omega_g \phi(a) \omega_h^{-1}.
		\]
	\end{cons}
	
	One of the most relevant examples in which we will apply this construction is the following, which constitutes a $G$-equivariant replacement of conjugation by a non-invariant element:
	
	\begin{ex}(Conjugation) \label{ex:conj-cocycle}
		Let $T \in R^\times$, $\psi \colon A \to R$ a $G$-algebra map and $\omega^T_g \defeq (g \cdot T) \cdot T^{-1}$. Then the map $\phi^T(a) = T\psi(a)T^{-1}$ is compatible with $\omega_g^T$ and we denote by $\overline{\psi}^T = \phi_{\omega^T} \colon M_GA \to M_GR$ the induced $G$-algebra map
		\begin{align*}
			\overline{\psi}^T \colon M_GA &\to M_GR \\
			\epsilon_{g,h} a &\mapsto \epsilon_{g,h} (gT) \psi(a) (hT^{-1})
		\end{align*}
	\end{ex}
	
	\begin{rmk}\label{rmk:G-inv-conj}
		In the previous setup, if $T$ is $G$-invariant then $\overline{\psi}^T = M_G(c_T \circ \psi)$, where $c_T \colon R \to R$ denotes conjugation by $T$.
	\end{rmk}
	
	The following shows that these maps determine quasi-homomorphisms:

		\begin{lem}\label{lem:quasi-homomorphism_MG}
		Let $f,\psi \colon A \to R$ be $G$-algebra maps into a unital $G$-algebra with a $G$-invariant ideal $I$ and let $T \in R^\times$. Suppose there is a $G$-invariant subring $J \subseteq R$ such that
		\begin{enumerate}
			\item $f(a) - T\psi(a)T^{-1} \in I$ for every $a \in A$; 
			\item $gT - T \in J$ and $gT^{-1} - T^{-1} \in J$ for every $g \in G$;
			\item $J\psi(A) \subseteq I$ and $\psi(A)J \subseteq I$.
		\end{enumerate}
		Then $(M_G f, \overline{\psi}^T)\colon M_GA \to M_GB \rhd M_G I$ is a quasi-homomorphism.
	\end{lem}
	
	\begin{proof}
		It stems from the fact that for each $a \in A$ and $g,h \in G$ we have the equality
		\[
		(M_Gf - \overline{\psi}^T)(\epsilon_{g,h}a) = \epsilon_{g,h}\big((f(a)-T\psi(a)T^{-1}) + (T - gT)\psi(a)(hT^{-1}) + T\psi(a)(T^{-1}-hT^{-1})  \big).
		\]
	\end{proof}
 
 	We now describe the $kk^G$ class of this quasi-homomorphism in the setup of Remark \ref{rmk:G-inv-conj}.
 	
 	\begin{prop}\label{prop:conjugation}
	 		Let $(f,\psi) \colon A \to R \rhd I$ be a $G$-quasi-homomorphism with $R$ unital. Let $J \subseteq R$ be a $G$-invariant subring with $J \cdot \psi(A), \psi(A) \cdot J \subseteq I$ and $u \in R^{\times}$ $G$-invariant with $u-1, u^{-1} -1 \in J$. Then
 		\[
 		[(f,\psi)] = [(f,c_{u} \circ \psi)] \in kk^G(A,I).
 		\]
 	\end{prop}
 	
 	\begin{proof}
 		We begin by noticing that $(f, c_u \circ \psi)$ is a quasi-homomorphism into $I$ because for every $a \in A$
 		\[
 		f(a) - u\psi (a)u^{-1} = (f(a)- \psi(a)) - [u-1,\psi(a)]u^{-1} \in I.
 		\]
 		Consider the upper left corner inclusion $j_1 \colon R \to M_2(R)$ that maps $I$ into the ideal $M_2(I)$. Note that in $kk^G(A,M_2(I))$ we have the following equalities:
 		\[
 		[(j_1 f, j_1 \psi)] = [j_1|_{I}] \circ [(f,\psi)], \: \: \: \: \: \: \: [(j_1 f, j_1 c_u \psi)] = [j_1|_{I}] \circ [(f,c_u \psi)].
 		\]
 		As ${j_1}|_I \colon I \to M_2(I)$ is a $kk^G$-equivalence, it suffices to check that both left hand-sides agree. Consider $U \defeq \mathrm{diag}(u,u^{-1}) \in M_2(R)^{\times}$ and note that $c_U \circ j_1 = j_1 \circ c_u$, so we are left to show that
 		\[
 		[(j_1 f, j_1 \psi)] = [(j_1 f, c_U j_1\psi)].
 		\]
 		Consider the $G$-invariant element
 		\[
 		U_t \defeq E_{21}(u^{-1}t)E_{12}((1-u)t)E_{21}(-t)E_{12}((1-u^{-1})t) \in GL_2R[t].
 		\]
 		Note that $U_0 = \text{id}_2$, $U_1 = U$ and, since $u-1,u^{-1}-1 \in J$ one checks that $U_t - \text{id}_2 \in M_2(J)[t]$. This last condition together with the property of $\psi$ tells us that $[U_t- \text{id}_2, j_1\psi(a)] \in M_2(I)[t]$ for every $a \in A$.
 		Therefore, as before, there is a well defined homotopy of quasi-homomorphisms
 		\[
 		(j_1 f, c_{U_t} j_1\psi) \colon A \to M_2(R) \rhd M_2(I)
 		\] 
 		and the conclusion follows from homotopy invariance and $M_2$-stability.
 	\end{proof}
	
	\subsection{Assembly maps} \label{subsec:assembly}
	We recall the construction of the \emph{$\mathbf{KH}$-assembly map} for any $G$-algebra $B$ and then we prove that it is natural for all morphisms in $kk^G$. For that, we will use the stable model category $\Sp$ of sequential spectra of pointed simplicial sets described in \cite{ellis2024algebraic}*{Appendix C.1} and the category of $G$-simplicial sets $\sset_G$ considered in \cite{cortinas2014isomorphism}*{Section 2}. Moreover, let $\Or(G)$ be the orbit category, whose objects are transitive $G$-sets $G/H$ and whose morphisms are $G$-equivariant maps.
	
	\begin{defn}
		For a $G$-algebra $B$, denote by $\mathbf{KH}_B \colon \Or(G) \to \Sp$ the functor
		\[
		\mathbf{KH}_B(G/H) \defeq \mathbf{KH}(\mathcal{R}(B  \rtimes G/H)),
		\]
		where $\mathcal{R} \colon \Cat_{\ell} \to \Alg_{\ell}$ is the functor described in \cite{ellis2024algebraic}*{Section 4} and $- \rtimes G/H$ denotes the crossed product by the transformation groupoid $G \ltimes G/H$ in the sense of \cite{ellis2024algebraic}*{Example 4.5}.
	\end{defn}	
	
	\begin{rmk}[Equivariant homology theory]
		There is a bifunctor $H^G(-,\mathbf{KH}_?) \colon \sset_G \times \Alg_G \to \Sp$ given by the coend
		\[
		H^G(Z,\mathbf{KH}_B) \defeq \int^{G/H} Z^H_+ \wedge \mathbf{KH}_B(G/H).
		\]
		For any $G$-algebra $B$, there is a weak equivalence $H^G(pt,\mathbf{KH}_B) \simeq \mathbf{KH}(B \rtimes G)$.
	\end{rmk}
	
	We now turn to the definition of the $KH$-assembly map. Let $\mathcal{F}$ be a non-empty family of subgroups closed under conjugation and inclusion of subgroups. As explained in \cite{cortinas2014isomorphism}*{2.7}, let $\mathcal{E}(G,\mathcal{F})$ be the simplicial model of the classifying space associated to the family $\mathcal{F}$ that is a cofibrant replacement of $pt$ for a suitable model structure in $\sset_G$.
	
	\begin{defn}
		The $\mathbf{KH}$-$\mathcal{F}$-assembly map with coefficients in a $G$-algebra $B$ is the map
		\[
		\mathcal{A}_{\mathcal{F}}^B \colon H^G(\mathcal{E}(G,\mathcal{F}),\mathbf{KH}_B) \to H^G(pt,\mathbf{KH}_B) \simeq \mathbf{KH}(B \rtimes G).
		\]
		induced by the projection $\mathcal{E}(G,\mathcal{F}) \to pt$. The \emph{$KH$-isomorphism conjecture with coefficients in $B$} asserts that $\mathcal{A}_{\mathcal{F}}^B$ is a weak equivalence of spectra when $\mathcal{F}$ is the family of finite subgroups of $G$.
	\end{defn}

	 The following is a result of \cite{cortinas2014isomorphism} which says that the isomorphism conjecture holds for some class of proper $G$-algebras which will be useful later on:
	
	\begin{lem}\label{lem:inheritance-homology}
		Let $G$ be a group acting on a set $X$ such that the stabilizers of $G \curvearrowright X$ belong to $\mathcal{F}$. Then, for any $G$-algebra $B$, the $\mathbf{KH}$-$\mathcal{F}$ assembly map is a weak equivalence of spectra
		\[
		\mathcal{A}^{B^{(X)}}_{\mathcal{F}} \colon H^G(\mathcal{E}(G,\mathcal{F}),\mathbf{KH}_{B^{(X)}}) \xrightarrow{\simeq} \mathbf{KH}(B^{(X)} \rtimes G). 
		\]
	\end{lem}
	
	\begin{proof}
		It is a direct consequence of \cite{cortinas2014isomorphism}*{Theorem 11.6} applied to the proper $G$-algebra $B^{(X)}$ over the discrete $0$-dimensional $(G,\mathcal{F})$-space $X$ and the functor $\mathbf{KH}$.
	\end{proof}
	
	We want to extend the functor $H^G(Z,\mathbf{KH}_-) \colon \Alg_G \to Sp$ to $kk^G$ so the assembly map becomes natural with respect to $kk^G$-morphisms. For that, we need the functor to take values in a triangulated category such as $\ho(\Sp)$ and prove that it descends. The following is essentially a consequence of \cite{ellis2024algebraic}*{Section 4}. Equip $\Fun(\Or(G),\Sp)$ with the projective model category structure.
	
	\begin{lem}
		The functor $\mathbf{KH}_? \colon \Alg_G \to \Fun(\Or(G),\Sp) \to \ho(\Fun(\Or(G),\Sp) )$ descends to a triangulated functor on $kk^G$.
	\end{lem}
	
	\begin{proof}
		We have to check that the functor is homotopy invariant, $G$-stable and an excisive homology theory. Since weak equivalences in $\Fun(\Or(G),\Sp)$ are defined objectwise, homotopy invariance and $G$-stability follow from the fact that, for each $G/H \in \Or(G)$, the functor
		\[
		\mathbf{KH}_?(G/H) \colon \Alg_G \to \Sp \to \ho(\Sp)
		\]
		factors through $kk^G$, which is a consequence of \cite{ellis2024algebraic}*{Proposition 4.17}. We are left to show that the functor is an excisive homology theory. Since $\mathbf{KH}_0 \simeq 0$ and $\Fun(\Or(G),\Sp)$ is stable, as pointed out in Remark \ref{rmk:modelcats}, it suffices to check that if $A \to B \to C$ is an extension of $G$-algebras then the canonical map
		\[
		\mathbf{KH}_A \to \text{hofib}(\mathbf{KH}_B \to \mathbf{KH}_C)
		\] 
		is a weak equivalence, which can be checked objectwise since homotopy fibers and weak equivalences are computed pointwise in the functor category. For an orbit $G/H$, \cite{ellis2024algebraic}*{Lemma 4.13} guarantees that there is a commutative diagram where the vertical arrows are weak equivalences
		\[\begin{tikzcd}
			{\mathbf{KH}(A \rtimes H)} & {\mathbf{KH}(B \rtimes H)} & {\mathbf{KH}(C \rtimes H)} \\
			{\mathbf{KH}_A(G/H)} & {\mathbf{KH}_B(G/H)} & {\mathbf{KH}_C(G/H)}
			\arrow[from=1-1, to=1-2]
			\arrow["\simeq"', from=1-1, to=2-1]
			\arrow[from=1-2, to=1-3]
			\arrow["\simeq"', from=1-2, to=2-2]
			\arrow["\simeq", from=1-3, to=2-3]
			\arrow[from=2-1, to=2-2]
			\arrow[from=2-2, to=2-3]
		\end{tikzcd}\]
		Finally, since homotopy $K$-theory $\mathbf{KH}$ is excisive, the upper row is a homotopy fiber sequence and so is the lower one, concluding the proof.
	\end{proof}
	
	As a consequence, we obtain the desired property:
	
	\begin{prop}\label{prop:KH-descends}
		For each $G$-simplicial set $Z$ the functor $H^G(Z,\mathbf{KH}_?) \colon \Alg_G \to \Sp \to \ho(\Sp)$ descends to $kk^G$. Moreover, any $G$-map $Z \to W$ induces a natural transformation of triangulated functors $H^G(Z,\mathbf{KH}_?) \to H^G(W,\mathbf{KH}_?)$ compatible with suspension.
	\end{prop}
	
	\begin{proof}
		As a consequence of \cite{ellis2024algebraic}*{Remark 2.9}, the functor $H^G(Z,-) \colon \Fun(\Or(G),Sp) \to Sp$ preserves weak equivalences and its left derived functor is $\ho(H^G(Z,-)) \colon \ho(\Fun(\Or(G),\Sp)) \to \ho(\Sp)$. Moreover, $H^G(Z,-)$ is a left Quillen functor since its right adjoint is given, for each $X \in \Sp$, by the functor $G/H \mapsto \text{map}_*(Z_+^H,X)$ which preserves fibrations and trivial fibrations as both are computed objectwise in a fixed orbit. Therefore, a general result (see \cite{hovey2007model}*{Proposition 6.4.1}) says that its derived functor $\ho(H^G(Z,-))$ is a triangulated functor. Thus, the previous lemma gives the following commutative diagram, which concludes the proof of the first assertion:
		\[\begin{tikzcd}
			{\Alg_G} & {\Fun(\Or(G),\Sp)} & \Sp \\
			{kk^G} & {\ho(\Fun(\Or(G),\Sp))} & {\ho(\Sp)}
			\arrow["{\mathbf{KH}_?}", from=1-1, to=1-2]
			\arrow[from=1-1, to=2-1]
			\arrow["{H^G(Z,\text{-})}", from=1-2, to=1-3]
			\arrow[from=1-2, to=2-2]
			\arrow[from=1-3, to=2-3]
			\arrow[dashed, from=2-1, to=2-2]
			\arrow[dashed, from=2-2, to=2-3]
		\end{tikzcd}\]
		Finally, any $G$-map $Z \to W$ gives a natural transformation $H^G(Z,-) \Rightarrow H^G(W,-)$ that descends to the homotopy categories and is compatible with suspensions because the shift acts over the spectrum variable. Moreover, the natural map commutes with the suspension and consequently induces a morphism of distinguished triangles. Precomposing with $kk^G \xrightarrow{\mathbf{KH}_?} \ho(\Fun(\Or(G),\Sp))$ gives the desired natural map.
	\end{proof} 
	
	\begin{coro}\label{coro:assembly-natural-kkG}
		The assembly $\mathcal{A}_{\mathcal{F}}^?$ maps distinguished triangles in $kk^G$ to morphisms of distinguished triangles in $\ho(\Sp)$.
	\end{coro}
	
	\begin{proof}
		Apply the preceding proposition to the $G$-map $\mathcal{E}(G,\mathcal{F}) \to pt$.
	\end{proof}
	
	\section{The algebraic version of the Julg-Valette operator} \label{sec:JV}
	
	The construction of the Julg-Valette operator is adapted from \cite{Julg2014} and will constitute an important tool in exhibiting the distinguished triangle in $kk^G$. We now introduce several constructions considered by Julg and Valette. Let us fix a vertex $O$ throught the whole section.
	
	\begin{defn}[Pytlik-Szwarc operator]
		Let $P \colon \ell^{(X^0)} \to \ell^{(X^0)}$ be the \emph{Pytlik-Szwarc operator} given by $P(\epsilon_O) = 0$ and $P(\epsilon_p) = \epsilon_{p'}$ where $p'$ is the vertex opposite to $p$ of the edge $|O|(p)$. 
		\end{defn}
		
		\begin{rmk}
			Given that the $G$-action preserves orientation, we have that $g \cdot P$ is the Pyltik-Szwarc operator based on $g \cdot O$. Furthermore, because the geodesics are of finite lenght, we have that $P^{(d(p,O))+1}\epsilon_p = 0$ for any vertex $p$. This implies that $(1-Pt) \in \Gamma_{x^0}[t]$ is invertible (cf. \cite{Julg2014}*{Lemma 1}) and its inverse is given by:
			\[
			(1-Pt)^{-1}\epsilon_p = \sum_{q \in [O,p]} \epsilon_qt^{d(p,q)}.
			\]
		\end{rmk}

	The following is motivated by the bijection of Lemma \ref{lem-pimsner-bijection}. Consider the $G$-algebra $\ell{(X^1 \sqcup \{\star\})}$, where $G$ has the trivial action in $\star$.
	
	\begin{defn}[Coboundary operator]
		Let $b \colon \ell^{(X^1 \sqcup \{\star\})} \to \ell^{(X^0)}$ be the \emph{coboundary operator} given by $b(\epsilon_e) = \epsilon_{t(e)} - \epsilon_{s(e)}$, for each $e \in X^1$ and $b(\epsilon_\star) = \epsilon_O$.
	\end{defn}
	
	The following is a signed version, named $\Phi$, of the Julg-Vallete operator $F$ that takes into account that we are working with oriented trees, as opposed to \cite{Julg2014}:
	
	\begin{defn}[Julg-Valette]\label{cons:JVoperator}
		Let $\Phi \colon \ell^{(X^0)} \to \ell{(X^1 \sqcup \{\star\})}$ be the operator induced by the (signed) bijection from Lemma \ref{lem-pimsner-bijection}. Concretely, $\Phi(\epsilon_O) = \epsilon_\star$ and for $p \neq O$
		\[
		\Phi(\epsilon_p) = \begin{cases}
			\epsilon_{|O|(p)} & \text{if } t(|O|(p)) = p \\
			-\epsilon_{|O|(p)} & \text{else.}
 		\end{cases}
		\]
	\end{defn}

	\begin{cons}
		This operator determines, for each $g \in G$, an element
		\[
		n_g \defeq \sum_{p \in [O,g\cdot O] \setminus \{O\}} \Phi(\epsilon_p) \in \ell^{(X^1 \sqcup \{\star\})}.
		\]
		Let $N_g$ be the nilpotent endomorphism in $\ell^{(X^1 \sqcup \{\star\})}$ given by $N_g(\epsilon_\star) = n_g$ and extended by zero. From its definition, it is clear that $N_g^2 = 0 = (g \cdot N_h)N_g$ and that $b(n_g) = \epsilon_{g \cdot O} - \epsilon_O$. It is straightforward to check, using that geodescis are unique, that $N \colon G \to \Gamma_{X^1 \sqcup \{\star\}}$ is a 1-cocycle. Namely, for every $g,h \in G$ we have that
		\[
		N_{gh} = N_g + g \cdot N_h.
		\]
		As highlighted in \cite{Julg2014}, this is the cocycle realizing explicitly the Haagerup property for groups acting properly on trees.
	\end{cons}
	
	The following lemma describes the relation between the previous operators and its proof adapts to the algebraic setup.
	
	\begin{lem}[\cite{Julg2014}*{Lemma 2}]\label{lem:relations-JV}
		For every $g \in G$ we have that
		\[
		b\Phi = 1 - P \: \: \: \: \: \: \text{ and } \: \: \: \: \: \: g \cdot b = b(1 + N_g).
		\]
		In particular, $g \cdot (1-P)^{-1} =  (g\Phi^{-1}) (1-N_g)\Phi(1-P)^{-1}$. \qed
	\end{lem}
	
	To conclude this section, we will introduce two polynomial cocycles $\omega,\nu \colon G \to \Gamma_{X^0}[t]$ that together give an algebraic version of Julg-Valette's homotopy in \cite{Julg2014}.
	
	\begin{cons}
		Consider $\omega,\nu \colon G \to \Gamma_{X^0}[t]$
		\begin{align*}
		\omega_g(t) &= (g\cdot(1-Pt)^{-1})(1-Pt) \\
		\nu_g(t) &= g\Phi^{-1}(1-N_gt)\Phi.
		\end{align*}
	\end{cons}
	
	\begin{rmk}
		We have that $\omega_g(0) = 1$ and, as a consequence of Lemma \ref{lem:relations-JV}, that
		\[
		\omega_g(1) = g \cdot (1-P)^{-1}(1-P) = g \Phi^{-1} (1-N_g)\Phi = \nu_g(1).
		\]
		In other words, $\omega(0),\nu(0) \colon G \to \Gamma_{X^0}$ are related via algebraic homotopies.
	\end{rmk}
	
		\begin{rmk}
		The formula defining $\omega$ is the Pytlik-Szwarc formula of \cite{Julg2014}*{Theorem 1}. Similarly, $\nu_g(0) = (g\Phi^{-1})\Phi$ coincides with the endpoint operator in \cite{Julg2014}*{Proposition 2} that, in the analytic setup, forms part of a Kasparov cycle whose class is $1-\gamma$, where $\gamma \in KK^G(\C,\C)$ is the so-called $\gamma$-element in Kasparov $KK^G$. Julg-Valette homotopy shows that $[\gamma] = 1 \in KK^G(\C,\C)$.
	\end{rmk}
	
	We end this section by proving that these elements define cocycles in the sense of Construction \ref{cons:1-cocycle} that differ from $1 \in \Gamma_{X^0}$ by a finitely supported matrix. We will combine this in the next section with the previous remark, which gives a homotopy connecting the identity cocycle and the one associated, in the sense of Example \ref{ex:conj-cocycle}, with conjugation by Julg-Valette operator $\Phi$.
	
	\begin{prop}\label{prop:omega-nu}
		The assignments $\omega,\nu \colon G \to (\Gamma_{X^0}[t])^{\times}$ satisfy the multiplicative $1$-cocycle condition of Construction \ref{cons:1-cocycle} and for any $g \in G$ we have that
		\[
		(\omega_g - 1), (\omega_g^{-1} - 1),(\nu_g - 1), (\nu_g^{-1} - 1) \in M_{X^0}[t].
		\]
	\end{prop}
	
	\begin{proof}
		It is straightforward to check that $\omega$ satisfies the cocycle condition. Furthermore, using that $N \colon G \to \Gamma_{X^0}$ is a 1-cocycle and that $(g\cdot N_h) N_g = 0$ we get the same for $\nu$. Note that we can write
		\[
		\omega_g - 1 = (g \cdot(1-Pt)^{-1})(g \cdot P - P)t
		\]
		The operator $g \cdot P - P$ maps to $0$ any vertex that does not lie in the geodesic $[O,g \cdot O]$. In particular, it is supported in a finite dimensional subspace. Since $(g \cdot(1-Pt)^{-1})$ is determined by a finite sum at each generator, we observe that $\omega_g - 1$ is a finitely supported matrix. An analogous argument shows that $\omega_g^{-1} - 1 \in M_{X^0}$. On the other hand, we have that
		\[
		\nu_g(t) - 1 = ((g\Phi^{-1}) \Phi - 1) - (g\Phi^{-1})N_g \Phi t.
		\]
		The first term is again a matrix supported in $\text{span}_{\ell}\langle \epsilon_p : p \in [O,g \cdot O] \rangle$. Furthermore, the second term vanishes in every $\epsilon_p$ with $p \neq O$ so it is also a finitely supported matrix. To conclude, an analogous argument shows that $\nu_g - 1 \in M_{X^0}$.
	\end{proof}

	\section{The distinguished triangle in \topdf{$kk^G$}{kkG}}\label{sec:triangle}
	
	In this section, we shall prove the main theorem of the article. The goal is to prove that there is a distinguished triangle in $kk^G$ containing $\ell$ and two $G$-algebras which, by Lemma \ref{lem:inheritance-homology}, satisfy the $\mathbf{KH}$-$\mathcal{F}$ isomorphism conjecture for any family $\mathcal{F}$ containing the stabilizers of a group $G$ acting on an oriented tree. In this setup, this will imply the isomorphism conjecture for the group $G$ with arbitrary coefficients, as discussed in Section \ref{sec:ap}. The triangle arises from the extension
	\[
	\ell^{(X^1)} \xrightarrow{i} \cc(\overline{X^1}) \xrightarrow{\text{ev}_{\infty}} \ell.
	\]
	Indeed, the main result of this section asserts that the middle term is $kk^G$-equivalent to the $G$-algebra $\ell^{(X^0)}$, induced by the discrete set $X^0$. In Section \ref{sec:disc}, we will discuss how these kind of results can be framed into a \emph{discretization problem} and we will fit the following map into that formalism:

	\begin{cons}\label{cons:theta}
		There is a map of $G$-algebras
		\begin{align} \label{map:theta}
			\theta \colon \ell^{(X^0)} \to M_{X^0}(\cc(\overline{X^1})),\: \: \: \: \: \epsilon_p \mapsto  \epsilon_{p,p}\chi_{\to p}
		\end{align}
	\end{cons}	

	The previous map is, up to corner inclusion, the pursued $kk^G$-equivalence:
	
	\begin{defn}
		We denote by $\alpha \in kk^G(\ell^{(X^0)}, \cc(\overline{X^1}))$ the class in $kk^G$ represented by
		\[
		\ell^{(X^0)} \xrightarrow{\theta } M_{X^0} \cc(\overline{X^1}) \simeq_{kk^G} \cc(\overline{X^1}),
		\]
		where the last map is the inverse map in $kk^G$ of the corner inclusion.
	\end{defn}
	
	\subsection{Pimsner constructions into the algebraic setup}
	
	In order to prove that the map \ref{map:theta} is a $kk^G$-equivalence, we will adapt the constructions of \cite{pimsner1986kk}*{Section 3} into the algebraic setup. First, let us set some notation:
	
	\begin{cons}
		For each $p \in X^0$, consider the set of incident edges to $p$:
		\[
		E_p \defeq s^{-1}(p) \sqcup t^{-1}(p).
		\]
		Moreover, regard $E \defeq \bigsqcup_{p \in X^0} E_p$ as a $G$-set and write 
		\[
		E = A \sqcup B,
		\] 
		where $A \defeq \{(s(e),e): e \in X^1\}, B \defeq \{(t(e),e): e \in X^1\}$. For each $e \in X^1$, denote by $a_e = (s(e),e) \in A$ and $b_e = (t(e),e) \in B$. Finally, consider the free $\ell$-module generated by this $G$-set and regard 
		\[
		\ell E \defeq \bigoplus_{p \in X^0} \ell^{(E_p)}
		\]
		as a right $\ell^{(X^0)}$-module together with the obvious left $G$-module structure. For each $p \in X^0$ and $e \in E_p$ write $\epsilon_{(p,e)}$ for the canonical elements in $\ell E$ that assemble into a $\ell$-linear basis.
	\end{cons}
	
	We need to choose an ambient $G$-algebra to perform our $K$-theoretic operations. For that end, recall the construction of the Wagoner cone \ref{def:wagoner-cone}.
	
	\begin{rmk}
		The Wagoner cone $\Gamma_E = \Gamma_{A \sqcup B}$ is a $G$-subalgebra of the $\ell$-linear endomorphisms of the $\ell$-module $\ell E.$
	\end{rmk}
	
	\begin{defn}
		We denote by $\Gamma(\ell E) \subseteq \Gamma_E$ the sub-$G$-algebra of $\ell^{(X^0)}$-linear endomorphisms of $\ell E$.
	\end{defn}
	
	Our ambient $G$-algebra $\Gamma(\ell E)$ has in fact a very simple description:
	
	\begin{rmk}
		$\Gamma(\ell E)$ coincides with the sub-$G$-algebra of $\Gamma_E$ of matrices supported in the blocks $E_p \times E_p$, for $p \in X^0$.
	\end{rmk}
	
	\begin{cons}
		Consider the $G$-algebra morphisms given, for each $e \in X^1$ and $p \in X^0$ as
		\begin{align*}
			\psi_+ \colon \cc(\overline{X^1}) &\to \Gamma(\ell E) \\
			\epsilon_e &\mapsto \epsilon_{a_e,a_e} \\
			\chi_{\to p} &\mapsto \sum_{e \in X^1_p} \epsilon_{a_e,a_e} + \sum_{e \in X^1} \epsilon_{b_e,b_e}
		\end{align*}
		and also
		\begin{align*}
			\psi_- \colon \cc(\overline{X^1}) &\to \Gamma(\ell E) \\
			\epsilon_e &\mapsto \epsilon_{b_e,b_e} \\
			\chi_{\to p} &\mapsto \sum_{e \in X^1_p} \epsilon_{b_e,b_e}
		\end{align*}
	\end{cons}
	
	Note that both $\psi_+$ and $\psi_-$ only take values in diagonal matrices.
	
	\begin{cons}
		For each vertex $O \in X^0$, there is an $\ell^{(X^0)}$-module morphism
		\begin{align*}
			T_O \colon \ell^{(X^0)} &\to  \bigoplus_{p \in X^0} \ell^{(E_p)} \\
			\epsilon_p &\mapsto \epsilon_{p,|O|(p)} \: \:\text{ if } p \neq O \\
			\epsilon_O &\mapsto 0.
		\end{align*}
		We denote by $T^*_O \colon \bigoplus_{p \in X^0} \ell^{(E_p)} \to \ell^{(X^0)}$ its \emph{adjoint} operator:
		\begin{align*}
			T_O^* \colon \bigoplus_{p \in X^0} \ell^{(E_p)} &\to \ell^{(X^0)} \\
			\epsilon_{p,e} &\mapsto \epsilon_p \: \: \text{ if } p \neq O, e = |O|(p)\\
			\epsilon_{p,e} &\mapsto 0 \: \: \: \: \:\text{ else}
		\end{align*}
	\end{cons}
	
	\begin{rmk}
		Recall that $G$ acts on the hom-sets of $\ell^{(X^0)}$-modules via conjugation. In particular, for each $g \in G$ we have $g \cdot T_O \defeq gT_O(g^{-1}(-))$. 
	\end{rmk}

	The following Lemma is due to Pimsner and its proof adapts readily to the algebraic setup
	
	\begin{lem}\cite{pimsner1986kk}*{Lemma 7} \label{lem:T_O}
		Let $O,O' \in X^0$. The following holds:
		\begin{enumerate}
			\item $1_{\Gamma_{X^0}} - T_O^*T_O = \text{pr}_O$, the projection into $O$-coordinate;
			\item $\psi_+(\chi_{\to O}) = \psi_-(\chi_{\to O}) + T_OT_O^*$ in $\Gamma(\ell E)$;
			\item $(T_O - T_{O'})$ is a finitely supported matrix;
			\item $g \cdot T_O = T_{g\cdot O}$ for every $g \in G$.
		\end{enumerate} \qed
	\end{lem}

	Let us define the analogue version of $\Gamma(\ell E)$ but with an extra copy of $X^0$.

	\begin{rmk}
		The canonical $\ell$-modules isomorphism is a right $\ell^{(X^0)}$ isomorphism and (left) $G$-equivariant:
		\[
		\ell E \oplus \ell^{(X^0)} \cong \bigoplus_{p \in X^0} \ell^{E_p \sqcup \{p\}}
		\]
	\end{rmk}	
	
	\begin{defn}
		We denote by $\Gamma(\ell E \bigoplus \ell{(X^0)}) \subseteq \Gamma_{E \sqcup X^0} = \Gamma_{A \sqcup B \sqcup X^0}$ the sub-$G$-algebra of $\ell^{(X^0)}$-linear endomorphisms of $\ell E \bigoplus \ell^{(X^0)}$.
	\end{defn}
	
	\begin{rmk}
		$\Gamma(\ell E \oplus \ell{(X^0)}) $ coincides with the sub-$G$-algebra of $\Gamma_{E \sqcup X^0}$ of matrices supported in blocks $(E_p \sqcup \{p\}) \times (E_p \sqcup \{p\})$, for $p \in X^0$. In particular, $\Gamma(\ell E \oplus \ell^{(X^0)})$ contains as a $G$-invariant bilateral ideal
		\[
		\bigoplus_{p \in X^0} M_{E_p \sqcup \{p\}} \lhd \Gamma(\ell E \oplus \ell^{(X^0)})
		\]
	\end{rmk}
	
	The previous remark motivates why we attach to $\ell E$ an additional copy of $\ell^{(X^0)}$. Indeed, for each $p \in X^0$ the corner inclusions $\ell \hookrightarrow M_{E_p} \sqcup \{p\}$ mapping $1 \to \epsilon_{p,p}$ ensemble into a $G$-algebra morphism
	\begin{equation}\label{map:iota}
		\iota \colon \ell^{(X^0)}  \hookrightarrow \bigoplus_{p \in X^0} M_{E_p \sqcup \{p\}} 
	\end{equation}
	which we show in Theorem \ref{thm:montero} is actually a $kk^G$-equivalence. In order to produce an inverse of the map \ref{map:theta}, we will construct a quasi-homomorphism landing in the ideal $ \bigoplus_{p \in X^0} M_{E_p \sqcup \{p\}} $ and then compose with the inverse in $kk^G$ of the map \ref{map:iota}. We begin by introducing the algebraic analogue of the operator called $T$ in \cite{pimsner1986kk}*{Section 3}.
	
	\begin{cons}
		For each vertex $O \in X^0$, consider the $\ell^{(X^0)}$-module morphism $T^{(O)} \colon \ell E \oplus \ell^{(X^0)} \to \ell E \oplus \ell^{(X^0)}$ given as the following matrix
		\[
		T^{(O)} = \begin{pmatrix}
			\text{id}_E - T_OT_O^* & T_O \\
			T_O^* & \text{id}_{\ell^{(X^0)}} -T_O^* T_O
		\end{pmatrix} \in \Gamma(\ell E \oplus \ell^{(X^0)}).
		\]
		Moreover, consider the $G$-algebra maps $\psi_0,\psi_1 \colon \cc(\overline{X^1}) \to \Gamma(\ell E \oplus \ell^{(X^0)})$ given as
		\[
		\psi_0(f) \defeq \psi_-(f) \oplus f(\infty)\text{id}_{\ell^{(X^0)}}
		\]
		and also
		\[
		\psi_1(f) \defeq \psi_+(f) \oplus 0.
		\]
	\end{cons}

	\begin{rmk}
		It is straightforward to check that $(T^{(O)})^2 = \text{id}$ and therefore $f \mapsto (T^{(O)})\psi_1(f)(T^{(O)})$ is an $\ell$-algebra morphism. Nevertheless, it fails in general to be $G$-equivariant since $T^{(O)} \in \Gamma(\ell E \oplus \ell^{(X^0)})$ is not $G$-invariant. Indeed, because of Lemma \ref{lem:T_O} we deduce that for every $g \in G$ we have that $g \cdot T^{(O)} = T^{(g \cdot O)}$.
	\end{rmk}
	
	Following Pimsner, one would want to show that the pair $(\psi_0,c_{T^{(O)}}(\psi_1))$ constitutes a valid quasi-homomorphism. Nevertheless, as the previous remark highlights the second leg fails to be $G$-equivariant. To solve this obstruction, we will make use of Lemma \ref{lem:quasi-homomorphism_MG}. Let us prove some properties of $\psi_0,\psi_1$ and $T^{(O)}$, for a fixed vertex $O \in X^0$.

	\begin{lem}\label{lem:T-difference-matrix}
		For any $O,O' \in X^0$ we have
		$T^{(O)} - T^{(O')} \in \bigoplus_{p \in X^0}M_{E_p\sqcup\{p\}}$.
	\end{lem}
	
	\begin{proof}
		The off-diagonal entries are $T_O - T_{O'}$ and $T_O^* - T_{O'}^*$, which lie in the ideal
		by Lemma \ref{lem:T_O}. Furthermore, by Lemma \ref{lem:T_O} the lower right entries differ by
		$\mathrm{pr}_{O'} - \mathrm{pr}_O$. For the upper left one,
		\[
		T_OT_O^* - T_{O'}T_{O'}^* = (T_O - T_{O'})T_O^* + T_{O'}(T_O - T_{O'})^* ,
		\]
		which lies in the ideal since the latter is two-sided.
	\end{proof}
	
	\begin{prop} \label{prop:quasi-morph}
	For every $f \in \cc(\overline{X^1})$ and any $O \in X^0$ we have that
	\[
	\psi_0(f) - T^{(O)}{\psi_1}(f)T^{(O)} \in \bigoplus_{p \in X^0} M_{E_p \sqcup \{p\}}.
	\]
	\end{prop}
	
	\begin{proof}
		
		Following Remark \ref{rmk:cc-generators}, it suffices to check it in generators of the form $\chi_{\to O} \in \cc(\overline{X^1})$ and $\epsilon_e \in \ell^{(X^1)}$ for $e \in X^1$. Note that, by definition, $\psi_+(\chi_e)$ and $ \psi_-(\chi_e)$ are finitely supported diagonal matrices and therefore $\psi_0(\chi_e)$ and $ \psi_1(\chi_e)$ belong to $\bigoplus_{p \in X^0} M_{E_p \sqcup \{p\}}$. Furthermore, because it is an ideal we have that 
		\[
		\psi_0(\epsilon_e)-T^{(O)}\psi_1(\epsilon_e)T^{(O)} \in \bigoplus_{p \in X^0} M_{E_p \sqcup \{p\}}.
		\]
		We are left to show that the claim holds for the generator $\chi_{\to O} \in \cc(\overline{X^1})$. In this case, note that for any $e \in X^1_O$ with $t(e) \neq O$ we have that $e \neq \overline{O(t(e))}$. Therefore, this implies that
		\[
		T_O^*\psi_-(\chi_{\to O}) = 0.
		\] 
		As a consequence we have the following expression
		\[
		T^{(O)}\psi_0(\chi_{\to O}) = \begin{pmatrix}
			\psi_-(\chi_{\to O}) & T_O \\
			0 & \text{Id}_{\cc(X^0)} - T_O^*T_O
		\end{pmatrix}.
		\]
		On the other hand, regard $\psi_+(\chi_{\to O})\in \Gamma(\ell E)$ as an operator $\ell E \to \ell E$ and note that if $p \neq O$ then
		\[
		\psi_+(\chi_{\to O})(\epsilon_{(p,|O|(p))}) = \epsilon_{(p,|O|(p))}.
		\]
		This means that $\psi_+(\chi_{\to O})T_O = T_O$ and therefore we have obtained the following expression:
				\[
		T^{(O)}\psi_0(\chi_{\to O}) - \psi_1(\chi_{\to O})T^{(O)} = \begin{pmatrix}
			\psi_-(\chi_{\to O}) - \psi_+(\chi_{\to O})(\text{Id}-T_OT_O^*) & 0 \\
			0 & \text{Id} - T_O^*T_O
		\end{pmatrix}.
		\]
		Furthermore, Lemma \ref{lem:T_O} and the expression $T_O = \psi_+(\chi_{\to O})T_O$ imply that
		\[
	(\psi_-(\chi_{\to O}) - \psi_+(\chi_{\to O})) + (\psi_+(\chi_{\to O})T_O)T_O^* = -T_OT_O^* + T_OT_O^* = 0.
		\]
		Again by Lemma \ref{lem:T_O}, this tells us that
		\[
		T^{(O)}\psi_0(\chi_{\to O}) - \psi_1(\chi_{\to O})T^{(O)} = \begin{pmatrix}
			0 & 0 \\
			0 & \text{Id} - T_O^*T_O
		\end{pmatrix} = \begin{pmatrix}
			0 & 0 \\
			0 & \text{pr}_O
		\end{pmatrix}.
		\]
		Note that, because ${T^{(O)}}{T^{(O)}} = \text{id}$ and $T_O \text{pr}_O = 0$, multiplying by $T^{(O)}$ gives
		\[
		\psi_0(\chi_{\to O}) - T^{(O)}\psi_1(\chi_{\to O})T^{(O)} = \begin{pmatrix}
			0 & 0 \\
			0 & \text{pr}_O
		\end{pmatrix} \in \bigoplus_{p \in X^0} M_{E_p \sqcup \{p \}}
		\]
		Thanks to Remark \ref{rmk:cc-generators} this concludes the proof.
	\end{proof}
	
	From the proof of the previous proposition, we extract the following result:
	
	\begin{coro} \label{coro:orthogonal}
		For every vertex $p \in X^0$ we have that
		\[
		\psi_0(\chi_{\to p}) - T^{(p)}\psi_1(\chi_{\to p})T^{(p)} = \begin{pmatrix}
			0 & 0 \\
			0 & \text{pr}_p
		\end{pmatrix}
		\]
	\end{coro}
	
	Let us apply the construction of Lemma \ref{lem:quasi-homomorphism_MG} to build the desired quasi-homomorphism:
	
	\begin{lem}
		There is a well-defined quasi-homomorphism $q_{T^{(O)}}$ given by
		\[
		(M_G(\psi_0), \overline{\psi_1}^{T^{(O)}}) \colon M_G(\cc(\overline{X^1}) \to M_G(\Gamma(\ell E \oplus \ell^{(X^0)})) \rhd M_G( \bigoplus_{p \in X^0} M_{E_p \sqcup \{p\}} ).
		\]
	\end{lem}
	
	\begin{proof}
		Let us check the conditions of Lemma \ref{lem:quasi-homomorphism_MG} when $A = \ell^{(X^0)}$, $R = \Gamma(\ell E \oplus \ell^{(X^0)})$, $T =  T^{(O)}$, $I = J = \bigoplus_{p \in X^0} M_{E_p \sqcup \{p\}}$. Indeed, condition $(1)$ follows from Proposition \ref{prop:quasi-morph}, condition $(2)$ from Lemma \ref{lem:T-difference-matrix} and condition $(3)$ from the fact that $J = I$ is an ideal.
	\end{proof}

	The previous lemma defines a class in $kk^G(\cc(\overline{X^1}),\bigoplus_{p \in X^0} M_{E_p \sqcup \{p\}})$. To finally consolidate the definition of a potential inverse for $\alpha$, we will use the following theorem that is adapted from \cite{cortinas2021algebraic} into the equivariant setup in the Appendix \ref{ap:corner-inclusion}.
	
	\begin{thm*}[\ref{thm:montero}]
		The corner inclusions $\ell \hookrightarrow M_{E_p \sqcup \{p\}}$ mapping $1 \to \epsilon_{p,p}$ induce a $kk^G$-equivalence
		\begin{align*}
			\iota \colon \ell^{(X^0)}  &\hookrightarrow \bigoplus_{p \in X^0} M_{E_p \sqcup \{p\}} \\
			\epsilon_p  &\mapsto \epsilon_{p,p}e_p 
		\end{align*}
	\end{thm*} 
	
	We have now arrived to the definition of $\beta$:
	
	\begin{defn}
		We denote by $\beta \in kk^G(\cc(\overline{X^1}),\ell^{(X^0)})$ the composition
		\[
		A \simeq_{kk^G} M_GA \xrightarrow{(M_G(\psi_0), \overline{\psi_1}^{T^{(O)}})} M_G(\bigoplus_{p \in X^0} M_{E_p \sqcup \{p\}} ) \cong \bigoplus_{p \in X^0} M_{E_p \sqcup \{p\}} \xrightarrow{[\iota]^{-1}} \ell^{(X^0)}.
		\]
	\end{defn}
	
	Note that the definition of $\beta$ depends on a choice of some vertex $O \in X^0$. Part of the results of the next section shows that the class defined by $\beta$ is actually independent of such choice.

	\subsection{The first composition in \topdf{$kk^G$}{kkG}}
	
	We wish to show that the composite $\beta \alpha$ is the identity of $\ell^{(X^0)}$ in $kk^G$. For that, we will introduce some auxiliary operators defined over a bigger unital $G$-algebra.
	
	\begin{defn}
		We denote by
		\[
		\mathcal{A}_{X^0} \defeq \Gamma_{X^0}(\Gamma(E\oplus \ell^{(X^0)}))
		\]
		the unital $G$-algebra of $X^0$-matrices with coefficients in $\Gamma(\ell E \oplus \ell^{(X^0)})$ whose rows and columns have finite support.
	\end{defn}
	
	\begin{rmk}
		The $G$-algebra $\mathcal{A}_{X^0}$ contains $M_{X^0}(\bigoplus_p M_{E_p \sqcup \{p\}})$ as a two-sided $G$-invariant ideal.
	\end{rmk}
	
	The following operator ensembles every $T^{(O)}$ in one diagonal $G$-invariant involution:
	
	\begin{defn}
	Consider $W \in \mathcal{A}_{X^0}$ the element given by
	\[
	W = \sum_{q \in X^0}\epsilon_{q,q} T^{(q)}.
	\]
	\end{defn}
	
	\begin{rmk}
		Note that $W^2 = \text{id}$ and $g \cdot W = W$ for every $g \in G$.
	\end{rmk}
	
	Thanks to the previous remark, note that $c_W \circ \psi_1$ is now a $G$-equivariant morphism, which failed for $T^{(O)}$ as $O$ is not necessarily fixed.
	
	\begin{prop}\label{prop:quasi-W}
		There is a well-defined quasi-homomorphism $q_W$ given by
		\[
		(M_{X^0}\psi_0,c_W \circ M_{X^0}\psi_1) \colon M_{X^0}(\cc(\overline{X^1})) \to \mathcal{A}_{X^0}\rhd M_{X^0}(\bigoplus_{p \in X^0} M_{E_p \sqcup \{p\}})
		\]
	\end{prop}
	
	\begin{proof}
		Consider any $ \epsilon_{p,q} f\in M_{X^0}(\cc(\overline{X^1}))$, for $f \in \cc(\overline{X^1})$, $p,q \in X^0$ and compute
		\[
		WM_{X^0}\psi_1(\epsilon_{p,q}f) W =\epsilon_{p,q} T^{(p)}\psi_1(f)T^{(q)} .
		\]
		Thus we get that
		\[
		(M_{X^0}\psi_0 - c_W \circ M_{X^0}\psi_1)(\epsilon_{p,q}f) = \epsilon_{p,q}(\psi_0(f) - T^{(p)}\psi_1(f)T^{(q)}).
		\]
		It suffices to check that $(\psi_0(f) - T^{(p)}\psi_1(f)T^{(q)}) \in \bigoplus_{p \in X^0} M_{E_p \sqcup \{p\}}$. Note that
		\[
		\psi_0(f) - T^{(p)}\psi_1(f)T^{(q)} = (\psi_0(f)- T^{(p)}\psi_1(f)T^{(p)}) - T^{(p)}\psi_1(f)(T^{(q)}-T^{(p)}).
		\]
		The first term belongs to the ideal because of Proposition \ref{prop:quasi-morph} and the second term belongs to the ideal because of Lemma \ref{lem:T-difference-matrix}.
	\end{proof}
	
	\begin{defn}
		Let $d \colon \ell^{(X^0)} \to M_{X^0}(\ell^{(X^0)})$ be the $G$-equivariant corner inclusion 
		\[
		d(\epsilon_p) = \epsilon_{p,p}\epsilon_p.
		\]
	\end{defn}
	
	\begin{prop}
		There is an orthogonal decomposition
		\[
		M_{X^0}(\psi_0)\circ \theta(h) = (W (M_{X^0}\psi_1\circ \theta)(h) W) + (M_{X^0}(\iota) \circ d)(h)
		\]
		for every $h \in \ell^{(X^0)}$, where $\iota$ is the map from Theorem \ref{thm:montero}. In particular, the quasi-homomorphism $(M_{X^0}\psi_0 \circ \theta,c_W \circ M_{X^0}\psi_1 \circ \theta)$ is represented by $[M_{X^0}(\iota) \circ d]$ in $kk^G$.
	\end{prop}
	
	\begin{proof}
		It suffices to check the equality in generators. For each $p \in X^0$, since $W$ is diagonal, conjugation acts diagonally and we get
		\[
		W M_{X^0}\psi_1(\epsilon_{p,p}\chi_{\to p}) W =\epsilon_{p,p} \left(T^{(p)} \psi_1(\chi_{\to p})T^{(p)} \right) .
		\]
		On the other hand, note that
		\[
		(M_{X^0}(\iota) \circ d)(\epsilon_p) = \epsilon_{p,p}\begin{pmatrix}
			0 & 0 \\
			0 & \text{pr}_p
		\end{pmatrix}  \in M_{X^0}(\bigoplus_{p \in X^0} M_{E_p \sqcup \{p \}})
		\]
		Therefore, equality is the content of Corollary \ref{coro:orthogonal}. Furthermore, for a fixed $p \in X^0$ orthogonality follows from the fact that $T^{(p)}$ and $\begin{pmatrix}
			0 & 0 \\
			0 & \text{pr}_p
		\end{pmatrix}$ commute and that for every $f \in \cc(\overline{X^1})$ we have that
		\[
		\psi_1(f) \begin{pmatrix}
			0 & 0 \\
			0 & \text{pr}_p
		\end{pmatrix}=\begin{pmatrix}
		0 & 0 \\
		0 & \text{pr}_p
		\end{pmatrix} \psi_1(f) = 0.
		\]
		The quasi-homomorphism assertion follows from the orthogonal decomposition.
	\end{proof}
	
	As a consequence, we get the following result
	\begin{coro} \label{coro:commutative-square}
		We have a commutative diagram in $kk^G$ given by
		\[\begin{tikzcd}
			{\ell^{(X^0)}} & {M_{X^0}(\cc(\overline{X^1}))}
			\\
			{M_{X^0}(\ell^{(X^0)})} & {M_{X^0}(\bigoplus_{p \in X^0}M_{E_p \sqcup \{p \}})}
			\arrow["\theta", from=1-1, to=1-2]
			\arrow["d"', from=1-1, to=2-1]
			\arrow["{q_W}", from=1-2, to=2-2]
			\arrow["{M_{X^0}(\iota)}"', from=2-1, to=2-2]
		\end{tikzcd}\]
	\end{coro}
	
	\begin{rmk}
		The previous corollary makes clear why we considered $W$. Indeed, by the definition of $\alpha$ we are left to identify the quasi-homomorphism $q_W$, up to corner inclusions, with $q_{T^{(O)}}$ defining $\beta$.
	\end{rmk}
		The following construction regards $T^{(O)}$ as a diagonal element of $\mathcal{A}_{X^0}$:
	
	\begin{defn}
		Consider for each $O \in X^0$ the element $\Delta(T^{(O)}) \in \mathcal{A}_{X^0}$:
		\[\Delta(T^{(O)}) = \sum_{p \in X^0}\epsilon_{p,p} T^{(O)} .
		\]
	\end{defn}
	
	We now extend the quasi-homomorphism of the definition of $\beta$ to $\mathcal{A}_{X^0}$. 
	
	\begin{lem}\label{lem:cons-T_O}
		There is a well-defined quasi-homomorphism $q_{\Delta(T^{(O)})}$ given by
		\[
		(M_GM_{X^0}\psi_0,\overline{M_{X^0}\psi_1}^{\Delta(T^{(O)})}) \colon M_GM_{X^0}\cc(\overline{X^1}) \to M_G\mathcal{A}_{X^0} \rhd M_{X^0}(\bigoplus_{p \in X^0} M_{E_p \sqcup \{p\}})
		\]
	\end{lem}
	
	\begin{proof}
		This is a consequence of Lemma \ref{lem:quasi-homomorphism_MG} applied to $T = \Delta(T^{(O)}), A = M_{X^0}\cc(\overline{X^1})$, $R = \mathcal{A}_{X^0}$, the ideal $I = M_{X^0}(\bigoplus_{p \in X^0} M_{E_p \sqcup \{p\}})$ and the subring of diagonal $X^0$-matrices with values in the ideal:
		\begin{align*}
		J_0 \defeq \prod_{x \in X^0} \left( \bigoplus_{p \in X^0} M_{E_p \sqcup \{p\}} \right) &\hookrightarrow \mathcal{A}_{X^0} \\
												(M_p)_{p \in X^0} &\mapsto \text{diag}_{p \in X^0}(M_p) 
		\end{align*}
		It is straightforward, using Lemma \ref{lem:T-difference-matrix}, that conditions $(1)-(3)$ of Lemma \ref{lem:quasi-homomorphism_MG} for the morphisms $M_{X^0}(\psi_0) \colon A \to R$ and $M_{X^0}(\psi_1) \colon A \to R$ are met. Therefore $q_{\Delta(T^{(O)})}$ is well-defined.
	\end{proof}
	
	Note that in the previous lemma $J_0$ is not an ideal in general, which justifies why Lemma \ref{lem:quasi-homomorphism_MG} is formulated with that generality. The next remark shows that, upon tensoring with $M_{X^0}$, the second leg of $q_{\delta(T^{(O)})}$ corresponds to the second leg of $q_{T^{(O)}}$.

	\begin{rmk} \label{rmk:T_O}
		After tensoring with $M_{X^0}$, we have a commutative diagram:
		\[\begin{tikzcd}
			{M_{X^0}M_G \cc(\overline{X^1})} && {M_{X^0}M_G \Gamma(\ell E \oplus \ell^{(X^0)})} \\
			\\
			{M_GM_{X^0} \cc(\overline{X^1})} && { M_GM_{X^0}\Gamma(\ell E \oplus \ell^{(X^0)})}
			\arrow["{M_{X^0}(\overline{\psi_1}^{T^{(O)}})}", from=1-1, to=1-3]
			\arrow["\cong"', from=1-1, to=3-1]
			\arrow["\cong", from=1-3, to=3-3]
			\arrow["{\overline{M_{X^0}\psi_1}^{\Delta(T^{(O)})}}"', from=3-1, to=3-3]
		\end{tikzcd}\]
		As a consequence, since the first legs of $M_{X^0}q_{T^{(O)}}$ and $q_{\Delta(T^{(O)})}$ also agree upon flipping the matrix algebras, we have a commutative diagram in $kk^G$
		\[\begin{tikzcd}
			{M_{X^0}M_G \cc(\overline{X^1})} & {M_{X^0}M_G (\bigoplus_{p \in X^0} M_{E_p \sqcup \{p \}}))} \\
			{M_GM_{X^0} \cc(\overline{X^1})} & {M_GM_{X^0}(\cc(\bigoplus_{p \in X^0} M_{E_p \sqcup \{p \}}))}
			\arrow["{M_{X^0}q_{T^{(O)}}}", from=1-1, to=1-2]
			\arrow["\cong"', from=1-1, to=2-1]
			\arrow["\cong", from=1-2, to=2-2]
			\arrow["{q_{\Delta(T^{(O)})}}"', from=2-1, to=2-2]
		\end{tikzcd}\]
	\end{rmk}
	
	As we previously discussed, we are left to show that the quasi-homomorphism $q_W$ coincides with $q_{\Delta(T^{(O)})}$, which constitutes the main result of this section and will be a consequence of Proposition \ref{prop:conjugation}.

	\begin{thm}
	There is a commutative square in $kk^G$
	\[\begin{tikzcd}
		{M_{X^0}\cc(\overline{X^1})} & {M_G(M_{X^0}\cc(\overline{X^1}))} \\
		{M_{X^0}(\bigoplus_{p \in X^0}M_{E_p \sqcup \{p \}})} & {M_G(M_{X^0}(\bigoplus_{p \in X^0}M_{E_p \sqcup \{p \}}))}
		\arrow["{\simeq_{kk^G}}", from=1-1, to=1-2]
		\arrow["{q_W}"', from=1-1, to=2-1]
		\arrow["{q_{\Delta(T^{(O)})}}", from=1-2, to=2-2]
		\arrow["{\simeq_{kk^G}}"', from=2-1, to=2-2]
	\end{tikzcd}\].

	\end{thm}
	
	\begin{proof}
		Given that $W \in \mathcal{A}_{X^0}$ is $G$-invariant, Remark \ref{rmk:G-inv-conj} says that $\overline{(M_{X^0}\psi_1)}^W = M_G (c_W \circ (M_{X^0}\psi_1)).$
		Therefore, because corner inclusions are natural, it suffices to prove the following equality of quasi-homomorphism classes in $kk^G$:
		\[
		(M_G(M_{X^0}\psi_0),\overline{M_{X^0}\psi_1}^{W}) = (M_G(M_{X^0}\psi_0),\overline{M_{X^0}\psi_1}^{\Delta(T^{(O)})})
		\]
		For that end, let us apply Proposition \ref{prop:conjugation}. Consider the even bigger ambient ring $\Gamma_G(\mathcal{A}_{X^0})$
		as well as the $G$-invariant element $u \in \Gamma_G(\mathcal{A}_{X^0})$ given by
		\[
		u = \sum_{g \in G}\epsilon_{g,g} (\Delta_{T^{(g \cdot O)}} \cdot W).
		\]
		Note that its inverse is given by $u^{-1} = \sum_{g \in G}\epsilon_{g,g} (W \cdot \Delta_{T{(g \cdot O)}})$. A straightforward computation shows that
		\[
		c_u(\overline{M_{X^0}\psi_1}^{W}) = \overline{M_{X^0}\psi_1}^{\Delta(T^{(O)})}.
		\]
		Therefore, consider $A = M_GM_{X^0} \cc(\overline{X^1})$, $R = \Gamma_G(\mathcal{A}_{X^0})$, $I= M_GM_{X^0}(\bigoplus_{p \in X^0} M_{E_p \sqcup \{p\}})$. Recall the subring $J_0$ of Lemma \ref{lem:cons-T_O} and let $J$ be the $G$-invariant subring of diagonal $G$-matrices with values in $J_0$
		\begin{align*}
		J\defeq \prod_{g \in G}J_0 &\hookrightarrow \Gamma_G(\mathcal{A}_{X^0}) \\ 
								(j_g)_{g \in G} &\mapsto \text{diag}_{g \in G}(j_g)
		\end{align*}
		Note that $J$ is not necessarily an ideal, but it has the property that for any $r \in R$ supported on finitely many positions of the $G$-index and of the $X^0$-index then $rJ,Jr \subseteq I$. Finally, take $f = M_G(M_{X^0}\psi_0)$ and $\phi = \overline{M_{X^0}\psi_1}^{W} = M_G(c_W(M_{X^0}\psi_1))$. It is straightforward to check, using Lemma \ref{lem:T-difference-matrix} and the property of $J$ that the conditions of Proposition \ref{prop:conjugation} are met and therefore we conclude the desired result.
		
	\end{proof}

	\begin{coro} \label{coro:diagram}
		There is a commutative diagram in $kk^G$:
\[\begin{tikzcd}
	{\ell^{(X^0)}} & {M_{X^0}(\cc(\overline{X^1}))} & {M_{G}(\cc(\overline{X^1}))} & {\cc(\overline{X^1})} \\
	{M_{X^0}(\ell^{(X^0)})} & {M_{X^0}(\bigoplus_{p \in X^0}M_{E_p \sqcup \{p \}})} & {M_{G}(\bigoplus_{p \in X^0}M_{E_p \sqcup \{p \}})} & {\ell^{(X^0)}}
	\arrow["\theta", from=1-1, to=1-2]
	\arrow["\alpha",bend left=15, from=1-1, to=1-4]
	\arrow["d"', from=1-1, to=2-1]
	\arrow["{\simeq_{kk^G}}", from=1-2, to=1-3]
	\arrow["{q_W}", from=1-2, to=2-2]
	\arrow["{\simeq_{kk^G}}", from=1-3, to=1-4]
	\arrow["{q_{T^{(O)}}}"', from=1-3, to=2-3]
	\arrow["\beta", from=1-4, to=2-4]
	\arrow["{M_{X^0}(\iota)}"', from=2-1, to=2-2]
	\arrow["{\simeq_{kk^G}}"', from=2-2, to=2-3]
	\arrow["{\simeq_{kk^G}}"', from=2-3, to=2-4]
\end{tikzcd}\]
	\end{coro}
	\begin{proof}
		It follows from naturallity of corner inclusions together with the previous theorem, the Remark \ref{rmk:T_O} and the Corollary \ref{coro:commutative-square}
	\end{proof}
	
	\begin{rmk}
		The previous corollary says that the definition of $\beta$ is independent of the choice of $\beta$.
	\end{rmk}
	
	To conclude the desired result, one would expect that $d \colon \ell^{(X^0)} \to M_{X^0}(\ell^{(X^0)})$ represents the class of a corner inclusion. Not only does this turns out to be true, but it is a particular instance of a more general fact about corner inclusions in equivariant $kk$-theory. We advise the reader to consult Appendix \ref{ap:corner-inclusion} in which we develop this framework and we apply it to prove that the map \ref{map:iota} is a $kk^G$-equivalence.
	
	\begin{thm}
		The composition $\beta \alpha$ is the identity of $\ell^{(X^0)}$ in $kk^G$.
	\end{thm}
	
	\begin{proof}
		Following the commutative diagram of Corollary \ref{coro:diagram}, the composition $\beta\alpha$ amounts to
		\[
		\ell^{(X^0)} \xrightarrow{d} M_{X^0}\ell^{(X^0)} \simeq_{kk^G} \ell^{(X^0)}.
		\]
		Therefore, it suffices to show that $d$ coincides in $kk^G$ with the class of the corner inclusion, but that is the content of Lemma \ref{lem:diagonal-inclusion}.
	\end{proof}
	
	\subsection{The second composition in \topdf{$kk^G$}{kkG}}
	
	We now proceed to show that the remaining composition is the identity. Our main tool will be to use the following extension, from which the distinguished triangle in $kk^G$ will rise:
	
	\begin{rmk} \label{rmk:SEC}
		There is an extension of $G$-algebras
		\[
		0 \to \ell^{(X^1)} \xrightarrow{i} \cc(\overline{X^1}) \xrightarrow{\text{ev}_{\infty}} \ell \to 0.
		\]
		It admits a non-equivariant splitting given by $\lambda \mapsto \lambda \chi_{\to O}$ for any vertex $O \in X^0$.
	\end{rmk}
	
	Our first step is to show the following result, analogous to \cite{pimsner1986kk}*{Proposition 12}.	
	
	\begin{thm}\label{thm:alphabeta}
		We have the following equalities in $kk^G$
		\begin{enumerate}
		\item $\alpha\beta \circ [i] = [i]$;
		\item $[\text{ev}_{\infty}] \circ \alpha\beta = [\text{ev}_{\infty}]$.
		\end{enumerate}
	\end{thm}

	We will need several steps to prove the Theorem \ref{thm:alphabeta}. But first, let us show how this theorem implies our desired result:
	
		\begin{prop}
		For every $G$-algebra $A$ the map 
		\[
		kk^G(A,\alpha \beta) \colon kk^G(A,\cc(\overline{X^1})) \to kk^G(A,\cc(\overline{X^1}))
		\]
		is an isomorphism of abelian groups.
	\end{prop}
	
	\begin{proof}
		The Theorem \ref{thm:alphabeta} says that we have a morphism of triangles in $kk^G$
		\[\begin{tikzcd}
			{\Omega (\ell)} & {\ell^{(X^1)}} & {\cc(\overline{X^1}) } & {\ell} \\
			{\Omega (\ell)} & {\ell^{(X^1)}} & {\cc(\overline{X^1}) } & {\ell }
			\arrow[from=1-1, to=1-2]
			\arrow[equal,from=1-1, to=2-1]
			\arrow["{i }", from=1-2, to=1-3]
			\arrow[equal,from=1-2, to=2-2]
			\arrow["{\text{ev}_{\infty} }", from=1-3, to=1-4]
			\arrow["{\alpha\beta}", from=1-3, to=2-3]
			\arrow[equal,from=1-4, to=2-4]
			\arrow[from=2-1, to=2-2]
			\arrow["{i }", from=2-2, to=2-3]
			\arrow["{\text{ev}_{\infty} }", from=2-3, to=2-4]
		\end{tikzcd}\]
		Therefore, the conclusion follows from the five lemma upon applying $kk^G(A,-)$.
	\end{proof}
	
	\begin{coro}
		The composition $\alpha\beta$ is the identity in $kk^G$.
	\end{coro}
	
	\begin{proof}
		Note that since $\beta\alpha$ is the identity, then the map $\alpha\beta$ is idempotent and it suffices to show that it is an isomorphism, which follows from the previous proposition applied to $A = \cc(\overline{X^1})$.
	\end{proof}

	We now focus on the first item of Theorem \ref{thm:alphabeta}. 
	
	\begin{rmk}
		The properties of quasi-homomorphism say that
		\[
		q_W \circ M_{X^0}[i] = (M_{X^0}(\psi_0 \circ i),c_W \circ (M_{X^0}(\psi_1\circ i)))
		\]
	\end{rmk}

	The following lemma describes $\beta \circ i$:

	\begin{lem}\label{lem:betai}
		The following classes coincide in $kk^G(M_{X^0}(\ell^{(X^1)}),M_{X^0}(\bigoplus_{p \in X^0}(M_{E_p \sqcup \{p\}})))$:
		\[
		q_W \circ M_{X^0}[i] = M_{X^0}(\psi_0\circ i,\psi_1\circ i) = M_{X^0}([\psi_0 \circ i] - [\psi_1 \circ i]).
		\]
		In particular, we have the following equality in $kk^G(\ell^{(X^1)},\ell^{(X^0)})$:
		\[
		\beta \circ [i] = [\iota]^{-1}([\psi_0 \circ i] - [\psi_1 \circ i]).
		\]
	\end{lem}
	
	\begin{proof}
		Note that both $M_{X^0}(\psi_0 \circ i)$ and $M_{X^0}(\psi_1 \circ i)$ land in the ideal $M_{X^0}(\bigoplus_{p \in X^0} M_{E_p \sqcup \{p\}})$ associated to the quasi-homomorphism of Theorem \ref{prop:quasi-W}. Indeed, that follows since, for every $e \in X^1$, we have that
		\[
		\psi_0 \circ i(\epsilon_e) = \epsilon_{b_e,b_e}, \: \: \: \: \: \: \: \psi_1 \circ i(\epsilon_e) = \epsilon_{a_e,a_e}.
		\] 
		Therefore, we can apply Proposition \ref{prop:conjugation} where $R = J = \mathcal{A}_{X^0}$ and the $G$-invariant element $W \in R$. This proves that
		\[
		(M_{X^0}(\psi_0 \circ i),c_W \circ (M_{X^0}(\psi_1\circ i))) = M_{X^0}(\psi_0\circ i,\psi_1\circ i).
		\] 
		The second equality follows from the fact that both legs of the quasi-homomorphism land in the ideal. Finally, the last assertion follows from Corollary \ref{coro:diagram} together with naturallity of corner inclusions.
	\end{proof}
	
	Recall the notation $\bigsqcup_{p \in X^0} E_p \sqcup \{p\} = A \sqcup B \sqcup X^0$.
	
	\begin{defn}
		Consider the $G$-algebra morphism
			\begin{align*}
			\Theta \colon \bigoplus_{p \in X^0} M_{E_p \sqcup \{p\}} &\to M_{A \sqcup B \sqcup X^0}	\cc(\overline{X^1}) \\
			\epsilon_p \epsilon_{a,b} &\mapsto  \epsilon_{a,b}\chi_{\to p}
		\end{align*}
		for each $p \in X^0$ and $a, b \in E_p \sqcup \{p\}$
	\end{defn}
	
	The $G$-algebra map $\Theta$ extends $\theta$ in the sense of the following remark:	
	
	\begin{rmk}
		There is a commutative square of $G$-algebras morphisms
\[\begin{tikzcd}
	{\ell^{(X^0)}} & {M_{X^0}\cc(\overline{X^1})} \\
	{\bigoplus_{p \in X^0} M_{E_p \sqcup \{p\}}} & {M_{A \sqcup B \sqcup X^0}\cc(\overline{X^1})}
	\arrow["\theta", from=1-1, to=1-2]
	\arrow["\iota"', hook, from=1-1, to=2-1]
	\arrow[hook, from=1-2, to=2-2]
	\arrow["\Theta"', from=2-1, to=2-2]
\end{tikzcd}\]
	\end{rmk}
	
	In order to prove the first item of the theorem, we will make use of the $G$-equivariant corner inclusions introduced in Appendix \ref{ap:corner-inclusion}.
	
	\begin{thm} \label{thm:firstitem}
		We have that $\alpha\beta \circ [i] = [i]$ in $kk^G$.
	\end{thm}
	
	\begin{proof}
		Let us first describe the left hand-side. According to Lemma \ref{lem:betai} together with the previous remark we have the following commutative diagram in $kk^G$
		\[\begin{tikzcd}
			{\cc(\overline{X^1}) } &&& {\bigoplus_{p \in X^0} M_{E_p \sqcup \{p\}}} && {\ell^{(X^0)}} \\
			\\
			{\ell^{(X^1)}} &&& {M_{A \sqcup B \sqcup X^0} \cc(\overline{X^1}) } && {\cc(\overline{X^1}) }
			\arrow["{[\iota]^{-1}\beta }", from=1-1, to=1-4]
			\arrow["\beta", bend left=20, dashed, from=1-1, to=1-6]
			\arrow["{\Theta}", from=1-4, to=3-4]
			\arrow["{\simeq_{kk^G}}"', hook', from=1-6, to=1-4]
			\arrow["\alpha", from=1-6, to=3-6]
			\arrow["{i}", from=3-1, to=1-1]
			\arrow["{[\Theta\psi_0i] - [\Theta\psi_1i ]}", dashed, from=3-1, to=3-4]
			\arrow["{\simeq_{kk^G}}"', hook', from=3-6, to=3-4]
		\end{tikzcd}\]
		In other words, $\alpha\beta \circ [i]$ coincides up to a corner inclusion with $[\Theta \psi_0 i] - [\Theta \psi_1i]$. Therefore, it suffices to show that in $kk^G$ the following triangle commutes
		\[\begin{tikzcd}
			{\ell^{(X^1)}} && {M_{A \sqcup B \sqcup X^0}\cc(\overline{X^1})} \\
			& {\cc(\overline{X^1})}
			\arrow["{[\Theta \psi_0 i] - [\Theta \psi_1i]}", from=1-1, to=1-3]
			\arrow["{i}"', from=1-1, to=2-2]
			\arrow["{\simeq_{kk^G}}"', hook', from=2-2, to=1-3]
		\end{tikzcd}\]
		Consider $a,b \colon X^1 \to A \sqcup B \sqcup X^0$ the $G$-maps given, for each $e \in X^1$, by
		\[
		e \mapsto a_e = (s(e),e), \: \: \: b \mapsto b_e = (t(e),e).
		\]
		associated to the source and target of the tree. With this notation
		\[
		\Theta \psi_0 i (\chi_e) = \epsilon_{b_e,b_e}\chi_{\to t(e)} \: \: \: \: \Theta \psi_1 i (\chi_e) = \epsilon_{a_e,a_e}\chi_{\to s(e)}.
		\]
		Lemma \ref{lem:source-target-decom} says that we have an orthogonal decomposition
		\[
		\theta \psi_0 i(\chi_e) = \epsilon_{b_e,b_e}\chi_e  + \epsilon_{b_e,b_e}\chi_{\to s(e)} .
		\]
		Recall the notation of Construction \ref{cons:iota-j} and see that
		\[
		\Sigma \colon \ell^{(X^1)} \xrightarrow{\iota_{b}} M_{A \sqcup B \sqcup X^0}(\ell^{(X^1)}) \hookrightarrow M_{A \sqcup B \sqcup X^0}(\cc(\overline{X^1}))
		\]
		is precisely the map $\epsilon_e \mapsto  \epsilon_{b_e,b_e}\chi_e$. Thanks to the orthogonal decomposition, the assignment $\Lambda(e) = \epsilon_{b_e,b_e}\chi_{\to s(e)} $ defines a $G$-algebra morphism such that
		\[
		[\theta \psi_0 i] = [\Sigma] + [\Lambda].
		\]
		In the first place, Corollary \ref{coro:corner-inclusions-kkG} says that $\iota_{b}$ is the class of the corner inclusion and naturallity implies that we have a commutative triangle in $kk^G$
		\[\begin{tikzcd}
			{\ell^{(X^1)}} && {M_{A \sqcup B \sqcup X^0}\cc(\overline{X^1})} \\
			& {\cc(\overline{X^1})}
			\arrow["{\Sigma}", from=1-1, to=1-3]
			\arrow["{i}"', from=1-1, to=2-2]
			\arrow["{\simeq_{kk^G}}"', hook', from=2-2, to=1-3]
		\end{tikzcd}\]
		It suffices to show that $[\Lambda] = [\Theta \psi_1 i]$. For that, we construct a homotopy just as in Proposition \ref{prop:iota-j-k}, so we advise the reader to consult the details in such proof. Note that the maps $a$ and $b$ are injective with disjoint image and therefore the sets $\{a_e,b_e\}_{e \in X^1}$ are pairwise disjoint. Define $u_e(t) \in \Gamma_{A \sqcup B \sqcup X^0}[t]$ as in the proof of Proposition \ref{prop:iota-j-k}. To define the desired homotopy $h \colon \ell^{(X^1)} \to M_{A \sqcup B \sqcup X^0}(\cc(\overline{X^1}))[t]$ it suffices to pick, for every $e \neq e'\in X^1$, orthogonal idempotents. For that, consider
		\[
		h(\epsilon_e) \defeq u_e(t)( \epsilon_{a(e),a(e)}\chi_{\to s(e)})u_e(t)^{-1}.
		\]
		Note that this is an idempotent element as $ \epsilon_{j_s(e),j_s(e)}\chi_{\to s(e)}$ is, and two of them are orthogonal since the sets $\{a_e,b_e\}_{e \in X^1}$ are pairwise disjoint. In summary, $h$ is a $G$-equivariant homotopy such that $\text{ev}_0 \circ h = \Theta \psi_1 i$ and $\text{ev}_1 \circ h = \Lambda$. As a consequence of homotopy invariance, we get that $[\Lambda] = [\Theta \psi_1 i]$, which shows the commutativity of the above triangle and therefore that
		\[
		\alpha\beta \circ [i ] = [i].
		\]
	\end{proof}
	
	We now focus on the second item of Theorem \ref{thm:alphabeta}. We will use the machinery built in Section \ref{sec:JV}. For technical reasons that we will highlight in Lemma \ref{lem:conj-Phi-splitting}, we will need to add an additional point $*$ fixed by the group $G$:
	
	\begin{rmk}
	The $G$-algebra $\Gamma_{A \sqcup B \sqcup X^0 \sqcup \{*\}}$, where $*$ is a fixed point, contains as a $G$-invariant ideal $M_{A \sqcup B \sqcup X^0 \sqcup \{*\}}$. There is a $G$-algebras inclusion $\Gamma(\ell E \oplus \ell^{(X^0)}) \hookrightarrow \Gamma_{A \sqcup B \sqcup X^0 \sqcup \{*\}}$ that maps the ideal $\bigoplus_{p \in X^0} M_{E_p \sqcup \{p\}}$ into $M_{A \sqcup B \sqcup X^0 \sqcup \{*\}}$.
	\end{rmk}
	
	The following remark describes the composition $[ev_{\infty}] \alpha$ in $kk^G$:
	
	\begin{rmk}\label{rmk:ev-alpha}
		The composition $\ell^{(X^0)} \xrightarrow{\theta} M_{X^0}\cc(\overline{X^1}) \xrightarrow{M_{X^0}\text{ev}_{\infty}} M_{X^0}$ coincides with the diagonal map $\epsilon_p \mapsto \epsilon_{p,p}$. In particular, we have a commuting diagram
		\[\begin{tikzcd}
			{\ell^{(X^0)}} & {M_{X^0}\cc(\overline{X^1})} & {M\cc(\overline{X^1})} \\
			{\bigoplus_{p \in X^0}M_{E_p \sqcup \{p\}}} & {M_{X^0}} & M_{A \sqcup B \sqcup X^0 \sqcup \{*\}} \\
			{\Gamma(\ell E \oplus \ell^{(X^0)})} & {\Gamma_{X^0}} & \Gamma_{A \sqcup B \sqcup X^0 \sqcup \{*\}}
			\arrow["\theta", from=1-1, to=1-2]
			\arrow["\iota"', hook, from=1-1, to=2-1]
			\arrow[hook, from=1-2, to=1-3]
			\arrow["{M_{X^0}\text{ev}_{\infty}}", from=1-2, to=2-2]
			\arrow["{M\text{ev}_{\infty}}", from=1-3, to=2-3]
			\arrow[hook, from=2-1, to=2-2]
			\arrow[hook, from=2-1, to=3-1]
			\arrow[hook, from=2-2, to=2-3]
			\arrow[hook, from=2-2, to=3-2]
			\arrow[hook, from=2-3, to=3-3]
			\arrow[hook, from=3-1, to=3-2]
			\arrow[hook, from=3-2, to=3-3]
		\end{tikzcd}\]
		Therefore, to prove that $[\text{ev}_{\infty}] \beta\alpha = [\text{ev}_{\infty}]$ it suffices to check that if we regard $q_{T^{(O)}}$ as a quasi-homomorphism into $\Gamma_{A \sqcup B \sqcup X^0 \sqcup \{*\}} \rhd M_{A \sqcup B \sqcup X^0 \sqcup \{*\}}$ then the class determined by it in $kk^G(\cc(\overline{X^1}),\ell)$ coincides with $\text{ev}_{\infty}$.
	\end{rmk}
	
		The main idea will be to use the bijection $X^1 \cong X^0 \setminus \{O\}$ of Lemma \ref{lem-pimsner-bijection} and its associated operator $\Phi \colon \ell^{(X^0)} \to \ell^{(X^1 \sqcup \{\star\})}$ introduced in Construction \ref{cons:JVoperator}. The following definition is the analogue of $\psi_0$ through that bijection:
	
		\begin{defn}
			We denote by $\psi_0' \colon \cc(\overline{X^1}) \to \Gamma_{A \sqcup B \sqcup X^1 \sqcup \{\star, *\}}$ the $G$-algebra map
			\[
			\psi_0'(f) \defeq \sum_{e \in X^1} (f(e)\epsilon_{b_e,b_e} + f(\infty)\epsilon_{e,e}). 
			\]
		\end{defn}
	
		We want to explicitly show the relation between $\psi_0$ and $\psi_0'$, that is implemented by $\Phi$. For that, let us fix some notation:
		
		\begin{cons}
		Extend $\Phi$ by the identity to a non-equivariant invertible operator 
			\[
			\widehat{\Phi} \colon \ell^{(A \sqcup B \sqcup X^0 \sqcup \{*\})} \to \ell^{(A \sqcup B \sqcup X^1 \sqcup \{\star,*\})}.
			\]
			The operator $\widehat{\Phi}$ determines a $G$-algebra isomorphism 
		\begin{align*}
			\text{Ad}_{\Phi} \colon M_G \Gamma_{A \sqcup B \sqcup X^0 \sqcup \{*\}} &\xrightarrow{\cong} M_G \Gamma_{A \sqcup B \sqcup X^1 \sqcup \{\star,*\}} \\
			\epsilon_{g,h}r &\mapsto \epsilon_{g,h} (g \cdot \widehat{\Phi})r(h \cdot \widehat{\Phi}^{-1})
		\end{align*}
		that maps $M_{A \sqcup B \sqcup X^0 \sqcup \{*\}}$ into $M_{A \sqcup B \sqcup X^1 \sqcup \{\star,*\}}.$
		\end{cons}

		\begin{rmk}\label{rmk:conj-Phi}
			It is straightforward to check that for any $f \in \cc(\overline{X^1})$
			\[
			\widehat{\Phi} \psi_0(f) \widehat{\Phi}^{-1} = \psi_0'(f) + f(\infty)\epsilon_{\star,\star}.
			\]
			Nevertheless, since $\widehat{\Phi} \in \Gamma_{A \sqcup B \sqcup X^0 \sqcup \{*\}}$ is not $G$-invariant, the map $f \mapsto \widehat{\Phi}\psi_0(f)\widehat{\Phi}^{-1}$ fails to be a $G$-algebra map and that is why we consider $\text{Ad}_{\Phi}$.
		\end{rmk}
		
		The spirit of the following technical lemma is to upgrade the previous remark for the equivariant conjugation by $\widehat{\Phi}$, namely $\text{Ad}_{\Phi}$. Its proof concentrates the machinery of Section \ref{sec:JV}.
		
	\begin{lem}\label{lem:conj-Phi-splitting}
		The following two classes coincide in  $kk^G(M_G\cc(\overline{X^1}),M_G(M_{A \sqcup B \sqcup X^1 \sqcup \{\star,*\}}))$
		\[
		[\text{Ad}_{\Phi}] \circ [(M_G \psi_0,\overline{\psi_1}^{T^{(O)}})] = [(M_G\psi_0',\overline{\psi_1}^{\widehat{\Phi}T^{(O)}\widehat{\Phi}^{-1}})] + [\text{Ad}_{\Phi}] \circ [M_Gj_{*}\text{ev}_{\infty}],
		\]
		where $j_* \colon \ell \to M_{A \sqcup B \sqcup X^0 \sqcup \{*\}}$ is the $*$-corner inclusion.
	\end{lem}
	
	\begin{proof}
		We begin by twisting the first leg of the quasi-homomorphism using the cocycles of Proposition \ref{prop:omega-nu} $\omega,\nu \colon G \to \Gamma_{X^0} \hookrightarrow \Gamma_{A \sqcup B \sqcup X^0 \sqcup \{*\}}$. For that, consider, as in Construction \ref{cons:1-cocycle}, the maps
		\[
	(\psi_0)_{\omega},(\psi_0)_{\nu} \colon M_G\cc(\overline{X^1}) \to \Gamma_{A \sqcup B \sqcup X^0 \sqcup \{*\}}[t].
		\]
		Proposition \ref{prop:omega-nu} implies that $(\psi_0)_{\omega}$ and $(\psi_0)_{\nu}$ coincide with $M_G\psi_0$ modulo $M_G(M_{A \sqcup B \sqcup X^0 \sqcup \{*\}})[t]$. Therefore, since $(M_G(\psi_0),\overline{\psi_1}^{T^{(O)}})$ defines a quasi-homomorphism, we get a quasi-homomorphism
		\[
		((\psi_0)_{\omega(t)},\overline{\psi_1}^{T^{(O)}}) \colon M_G \cc(\overline{X^1}) \to \Gamma_{A \sqcup B \sqcup X^0 \sqcup \{*\}}[t], \rhd M_G(M_{A \sqcup B \sqcup X^0 \sqcup \{*\}})[t]
		\]	
		which in $t = 0$ coincides with $(M_G \psi_0,\overline{\psi_1}^{T^{(O)}})$, and also
		\[
		((\psi_0)_{\nu(t)},\overline{\psi_1}^{T^{(O)}}) \colon M_G \cc(\overline{X^1}) \to \Gamma_{A \sqcup B \sqcup X^0 \sqcup \{*\}}[t] \rhd M_G(M_{A \sqcup B \sqcup X^0 \sqcup \{*\}})[t].
		\]
		Therefore, by homotopy invariance and the fact that $\omega(1) = \nu(1)$ we have that
		\[
		[(M_G \psi_0,\overline{\psi_1}^{T^{(O)}})] = [((\psi_0)_{\nu(0)},\overline{\psi_1}^{T^{(O)}})].
		\]
		Recall that $\nu(0)_g = (g \cdot \widehat{\Phi}^{-1})\widehat{\Phi}$ and applying Remark \ref{rmk:conj-Phi} we see that
		\[
		\text{Ad}_{\Phi} \circ (\psi_0)_{\nu(0)}(\epsilon_{g,h} f) = \epsilon_{g,h} \widehat{\Phi} \psi_0(f) \widehat{\Phi}^{-1} = \epsilon_{g,h}(\psi_0'(f) + f(\infty) \epsilon_{\star,\star}).
		\]
		Let $j_{\star} \colon \ell \to \Gamma_{A \sqcup B \sqcup X^1 \sqcup \{\star, *\}}$ be the $\star$-corner inclusion. Since $\star$ is fixed by $G$, it is a $G$-algebra map. Since the images of $\psi_0'$ and $j_{\star}$ are orthogonal we obtain a decomposition as follows:
		\[
		\text{Ad}_{\Phi} \circ (\psi_0)_{\nu(0)} = M_G(\psi_0') + M_G(j_{\star}\text{ev}_{\infty}).
		\]
		On the other hand, since $\psi_1$ takes values in $\Gamma_{A \sqcup B}$ one can regard it as a $G$-algebra map into $\Gamma_{A \sqcup B \sqcup X^1 \sqcup \{\star,*\}}$, extending by zero. Taking this into account, it is clear that 
		\[
		\text{Ad}_{\Phi} \circ \overline{\psi_1}^{T^{(O)}} = \overline{\psi_1}^{\widehat{\Phi}T^{(O)}\widehat{\Phi}^{-1}}.
		\]
		Using that both $\star$ and $*$ are $G$-fixed points, we have that $[j_{\star}] = [j_*]$. Furthermore, since $*$ is fixed by $\widehat{\Phi}$ we have that $\text{Ad}_{\Phi}$ commutes with the $*$-corner inclusion. Summing everything up, we proved that $\text{Ad}_{\Phi} \circ [(M_G \psi_0,\overline{\psi_1}^{T^{(O)}})]$ coincides with
		\[
		[(M_G(\psi_0'+ j_{\star}\text{ev}_{\infty}),\overline{\psi_1}^{\widehat{\Phi}T^{(O)}\widehat{\Phi}^{-1}})] = [(M_G\psi_0',\overline{\psi_1}^{\widehat{\Phi}T^{(O)}\widehat{\Phi}^{-1}})] +[\text{Ad}_{\Phi}] \circ  [M_Gj_{*}\text{ev}_{\infty}].
		\]
		
	\end{proof}
	
	Having the previous technical lemma, we are almost ready to prove the second part of Theorem \ref{thm:alphabeta}. Set, for each $e \in X^1$, the subspace $V_{e} \defeq \text{span}_{\ell} \{\epsilon_{a_e},\epsilon_{b_e},e\} \subseteq \ell^{(A \sqcup B \sqcup X^1)}$ and let us describe the operator $\widehat{\Phi}T^{(O)}\widehat{\Phi}^{-1}$ in that basis:
	
	\begin{rmk}\label{rmk:operator-phiTphi}
		The operator $\widehat{\Phi}T^{(O)}\widehat{\Phi}^{-1}$ as an endomorphism $\ell^{(A \sqcup B \sqcup \{\star,*\})}$ fixes both $\star$, $*$ and for each $e \in X^1$ is given by
		\[
		(\widehat{\Phi}T^{(O)}\widehat{\Phi}^{-1})|_{V_e} = \begin{pmatrix}
			0 & 0 & -1 \\
			0 & 1 & 0 \\
			-1 & 0 & 0 
		\end{pmatrix} \: \: \text{if } e \in X^1_O, \: \: \: \: \: \: 		(\widehat{\Phi}T^{(O)}\widehat{\Phi}^{-1})|_{V_e} = \begin{pmatrix}
		1 & 0 & 0 \\
		0 & 0 & 1 \\
		0 & 1 & 0 
		\end{pmatrix} \: \: \text{if } e \notin X^1_O.
		\]
	\end{rmk}
	
	The previous remark shows that in this step the orientation of the trees plays a lead role. We now prove the main theorem:
	
	\begin{thm}
		We have that $[\text{ev}_{\infty}] \circ \alpha\beta = [\text{ev}_{\infty}]$ in $kk^G$.
	\end{thm}
	
	\begin{proof}
		According to Remark \ref{rmk:ev-alpha}, it suffices to regard the quasi-homomorphism from the definition of $\beta$ as one into $\Gamma_{A \sqcup B \sqcup X^0 \sqcup \{*\}} \rhd M_{A \sqcup B \sqcup X^0 \sqcup \{*\}}$ and then check that this coincides in $kk^G$ with $\text{ev}_{\infty}$. Since $[\text{Ad}_{\Phi}]$ is an isomorphism, Lemma \ref{lem:conj-Phi-splitting} reduces this to proving that
		\[
		[(M_G\psi_0',\overline{\psi_1}^{\widehat{\Phi}T^{(O)}\widehat{\Phi}^{-1}})] = 0.
		\]
		We will produce a homotopy of quasi-homomorphisms between this class and $[(M_G\psi_0',M_G\psi_0')] = 0$. Consider the $G$-invariant element $\Pi \in \Gamma_{A \sqcup B \sqcup X^1 \sqcup \{\star, *\}}$ that is given in each $V_e$ as 
		\[
		\Pi|_{V_e} = \begin{pmatrix}
			0 & 0 & -1 \\
			1 & 0 & 0 \\
			0 & 1 & 0
		\end{pmatrix}
		\]
		and extended by the identity. Furthermore, consider the (possibly non $G$-invariant) element $S \defeq  (\widehat{\Phi} T^{(O)} \widehat{\Phi}^{-1}) \Pi^{-1} \in \Gamma_{A \sqcup B \sqcup X^1 \sqcup \{\star, *\}}$. It is straightforward to check that $ \psi_1(f)  = \Pi^{-1}\psi_0'(f)\Pi$ for any $f \in \cc(\overline{X^1})$. Since $\Pi$ is $G$-invariant, this implies that
		\[
		\overline{\psi_1}^{\widehat{\Phi}T^{(O)}\widehat{\Phi}^{-1}} = \overline{\psi_0'}^S.
		\]
		To construct the homotopy of quasi-homomorphisms, we will define elements $S_t \in \Gamma_{A \sqcup B \sqcup X^1 \sqcup \{\star, *\}}[t]$ such that $S_0 = 1$ and $S_1 = S$ and apply Lemma \ref{lem:quasi-homomorphism_MG}. To this end, note that Remark \ref{rmk:operator-phiTphi} implies that for each $e \in X^1$
		\[
		S|_{V_e} = 
			\begin{pmatrix}
				1 & 0 & 0 \\
				0 & 0 & 1 \\
				0 & -1 & 0
			\end{pmatrix} \: \: \: \text{if } e \in X^1_O,  \: \: \: \: \: \: \: \:  S|_{V_e} = \begin{pmatrix}
			0 & 1 & 0 \\
			-1 & 0 & 0 \\
			0 & 0 & 1				
			\end{pmatrix} \: \: \: \text{if } e \notin X^1_O
		\]
		Consider the element $S_t \in \Gamma_{A \sqcup B \sqcup X^1 \sqcup \{\star,*\}}[t]$ that arises from the polynomial homotopy of Proposition \ref{prop:iota-j-k} applied to the subspace $\{b_{e},e\}$ if $e \in X^1_O$, and to $\{a_{e},b_{e}\}$ if $e \notin X^1_O$. This homotopy connects the $2\times 2$ identity matrix with the matrix $\begin{pmatrix}
			0 & 1 \\
			-1 & 0
		\end{pmatrix}$ of the corresponding linear subspace. Finally, extend the arising operator by the identity to obtain an element $S_t$ with the property that $S_0 = 1$ and $S_1 = S$. We are left to verify that 
		\[
		(M_G \psi_0', \overline{\psi_0'}^{S_t}) \colon M_G \cc(\overline{X^1}) \to M_G\Gamma_{A \sqcup B \sqcup X^1 \sqcup \{\star,*\}}[t] \rhd M_G M_{A \sqcup B \sqcup X^1 \sqcup \{\star,*\}}[t]
		\]
		is a well-defined quasi-homomorphism and conclude by homotopy invariance. Let us check the hypothesis of Lemma \ref{lem:quasi-homomorphism_MG} for the case where $T = S_t$, 
		\[
		I = J = M_G M_{A \sqcup B \sqcup X^1 \sqcup \{\star,*\}}[t].
		\]
		Note that $g \cdot S_t$ differs from $S_t$ only in the blocks associated with $e \in X^1_O \triangle X^1_{g \cdot O}$ which, by Lemma \ref{lem-pimsner}, is a finite set and therefore $(g \cdot S_t - S_t) \in M_{A \sqcup B \sqcup X^1 \sqcup \{\star,*\}}[t].$
		Finally, it is straightforward to check that for any $f \in \cc(\overline{X^1})$ we have that
		\[
		\psi_0'(f) - S_t\psi_0'(f)S_t^{-1} \in M_{A \sqcup B \sqcup X^1 \sqcup \{\star,*\}}[t]
		\]
		and so we conclude by Lemma \ref{lem:quasi-homomorphism_MG} that this is a well-defined quasi-homomorphism. Finally,
		\[
		[(M_G\psi_0',\overline{\psi_1}^{\widehat{\Phi}T^{(O)}\widehat{\Phi}^{-1}})] = [(M_G\psi_0',\overline{\psi_0'}^{S})] = [(M_G\psi_0',M_G\psi_0')] = 0.
		\]
	\end{proof}

	Summing up what we did so far, we have the following result:
	
	\begin{thm}\label{thm:main}
		Let $G$ be a group acting on an oriented tree. Then the map
		\[
		\theta \colon \ell^{(X^0)} \to M_{X^0}(\cc(\overline{X^1}))
		\]
		is a $kk^G$-equivalence. \qed
	\end{thm}

	\subsection{The triangle}
		Let us now show that our previous theorem determines a distinguished triangle in $kk^G$, as in \cite{pimsner1986kk}*{Section 4}:
	\[
	\ell^{(X^1)} \xrightarrow{t_* - s_*} \ell^{(X^0)} \xrightarrow{\epsilon} \ell
	\]
	
	\begin{cons}
		We denote by $\epsilon \in kk^G(\ell^{(X^0)},\ell)$ the class determined by the $G$-algebra map 
		\[
		(M_{X^0}\ev_{\infty}) \circ \theta \colon \ell^{(X^0)} \to M_{X^0}, \: \: \: \: \epsilon_p \mapsto \epsilon_{p,p}.
		\] 
		Moreover, consider the $G$-algebra map 
		\[
		s_{\#} \colon \ell^{(X^1)} \to M_{X^1}\ell^{(X^0)}, \: \: \: \: \epsilon_{e} \mapsto \epsilon_{e,e}\epsilon_{s(e)}
		\]
		and the respective $t_{\#}$. Furthermore, denote by $s_*,t_* \in kk^G(\ell^{(X^1)},\ell^{(X^0)})$ the determined classes. 
	\end{cons}
	
	\begin{lem}\label{lem:map-dist-triangle}
		The classes $[\iota]^{-1} \circ [\psi_0 \circ i]$ and $[\iota]^{-1} \circ [\psi_1 \circ i]$ coincide with $t_*$ and $s_*$.
	\end{lem}
	
	\begin{proof}
		Let us prove it for $\psi_0$ and the analogous argument will work for $\psi_1$. Recall the $G$-algebra map $\text{inc}$ from the proof of Theorem \ref{thm:montero} and the $G$-equivariant map $b \colon X^1 \to A \sqcup B \sqcup X^0$ from the proof of Theorem \ref{thm:firstitem}. The claim now follows from the commutativity of the following diagram together with naturallity of corner inclusions:
\[\begin{tikzcd}
	{\ell^{(X^1)}} & {\bigoplus_{p \in X^0}M_{E_p \sqcup \{p\}}} & {\ell^{(X^0)}} \\
	{M_{X^1}(\ell^{(X^0)})} & {M_{A\sqcup B \sqcup X^ 0}(\ell^{(X^0)})}
	\arrow["{\psi_0 \circ i}", from=1-1, to=1-2]
	\arrow["{t_{\#}}"', from=1-1, to=2-1]
	\arrow["{\text{inc}}", from=1-2, to=2-2]
	\arrow["\iota"', from=1-3, to=1-2]
	\arrow["{M_b}"', from=2-1, to=2-2]
\end{tikzcd}\]
	\end{proof}

	\begin{thm}\label{thm:triangle}
		There is a distinguished triangle in $kk^G$ of the form
		\[
		\ell^{(X^1)} \xrightarrow{t_* - s_*} \ell^{(X^0)} \xrightarrow{\epsilon} \ell.
		\]
	\end{thm}
	
	\begin{proof}
		The short exact sequence $\ell^{(X^1)} \xrightarrow{i} \cc(\overline{X^1}) \xrightarrow{\text{ev}_{\infty}} \ell$ determines a distinguished triangle in $kk^G$. Compose with the $kk^G$-equivalence $\cc(\overline{X^1}) \simeq_{kk^G} \ell^{(X^0)}$ to get a distinguished triangle
		\[
		\ell^{(X^1)} \xrightarrow{[\beta] \circ i} \ell^{(X^0)} \xrightarrow{\text{ev}_{\infty}\alpha} \ell.
		\]
		By definition we have that $\text{ev}_{\infty}\alpha = \epsilon$. Finally, note that Lemma \ref{lem:betai} says the first map amounts, upon applying $[\iota]^{-1}$, to $[\psi_0 \circ i] - [\psi_1 \circ i]$ and therefore the conclusion follows from Lemma \ref{lem:map-dist-triangle}.
	\end{proof}
	
	\begin{coro} \label{coro:triangle-with-coeffs}
		For any $G$-algebra $B$ there is a distinguished triangle in $kk^G$
		\[
		B^{(X^1)} \xrightarrow{B \otimes (t_* - s_*)} B^{(X^0)} \xrightarrow{B \otimes \epsilon} B.
		\]
		Furthermore, there is a distinguished triangle in $kk$
		\[
		B^{(X^1)} \rtimes G \to B^{(X^0)} \rtimes G \to B \rtimes G.
		\]
	\end{coro}
	
	\section{Applications to \topdf{$KH$}{KH}-isomorphism conjectures} \label{sec:ap}

	We begin this section by proving our main result, which extends the inheritance result of \cite{bartels2006isomorphism} to a version of the $\mathbf{KH}$-$\mathcal{F}$ isomorphism conjecture with coefficients in any $G$-algebra. Afterwards, we will explicitly describe the long exact sequence obtained in $kk$-groups and use that to recover the fundamental theorem of homotopy $K$-theory.
	
	\begin{thm}\label{thm:inheritance}
		Let $G$ be a group acting on a tree and $\mathcal{F}$ be a family of subgroups closed under inclusions and conjugation that contains the vertex and edge stabilizers. For any $G$-algebra $B$, the assembly map is a weak equivalence:
		\[
		\mathcal{A}^B_{\mathcal{F}} \colon H^G(\mathcal{E}(G,\mathcal{F}),\mathbf{KH}_B) \to \mathbf{KH}(B \rtimes G)
		\]
	\end{thm}
	
	\begin{proof}
		As Remark \ref{rmk:non-oriented-action} points out, we can assume that the group acts on an oriented tree, preserving its orientation. Proposition \ref{prop:KH-descends} says that, for any $G$-space $Z$, the functor $H^G(Z,\mathbf{KH}_-) \colon kk^G \to \ho(\Sp)$ is excisive and therefore Corollary \ref{coro:triangle-with-coeffs} determines a distinguished triangle in $\ho(\Sp)$
		\[
		H^G(Z,\mathbf{KH}_{B^{(X^1)}}) \to H^G(Z,\mathbf{KH}_{B^{(X^0)}}) \to  H^G(Z,\mathbf{KH}_{B}).
		\]
		Furthermore, naturality of the assembly map due to Corollary \ref{coro:assembly-natural-kkG} gives a map of distinguished triangles whose left and middle vertical maps are equivalences, because of Lemma \ref{lem:inheritance-homology}. Finally, the five lemma concludes that the assembly map $\mathcal{A}_{\mathcal{F}}^B$ is a weak equivalence.
	\end{proof}
		
	Let us decompose each term of the distinguished triangle in orbits, using the following lemma that extends \cite{cortinas2026discretisation}*{Lemma 3.1} to a version with coefficients in an arbitrary $G$-algebra:
	
	\begin{lem}\label{lem:matrix-decomposition}
		Let $G$ be a group acting on a set $X$ and $B$ a $G$-algebra. Pick $s \colon X/G \to X$ a set-theoretic section of the projection and, for each $x \in s(X/G)$ and $y \in G \cdot x$, choose $\gamma_y \in G$ such that $\gamma_y \cdot x = y$ (if $y = x$ choose $\gamma_y = 1$). Then there is an $\ell$-algebra isomorphism
		\begin{align*}
			B^{(X)} \rtimes G &\xrightarrow{\cong} \bigoplus_{x \in s(X/G)} M_{G \cdot x} (B \rtimes G_x) \\
			(b e_z) \rtimes g &\mapsto (\epsilon_{z,g^{-1}z)}((\gamma_z^{-1} \cdot b) \rtimes (\gamma_z^{-1}g\gamma_{g^{-1} z})).
		\end{align*}  
	\end{lem}
	
	\begin{proof}
		It is direct to see that the inverse is given, for $x \in s(X/G)$, $g \in G_x$, $b \in B$ and $z,y \in G \cdot x$, by
		\[
		\epsilon_{z,y}(b \rtimes g) \mapsto ((\gamma_z \cdot b)e_z) \rtimes (\gamma_zg\gamma_y^{-1}).
		\]
	\end{proof} 
	
	We follow \cite{pimsner1986kk}*{Section 4} to obtain a long exact sequence in homotopy $K$-theory.
	
	\begin{cons}\label{cons:quotient-representatives}
		Let $E \subseteq X^1$ and $V \subseteq X^0$ be sets of representatives of $X^1/G$ and $X^0/G$, respectively. For each $e \in X^1$ and $p \in X^0$, pick $\gamma_{e},\tau_p \in G$ such that $\gamma_{e} \cdot [e] = e$ and $\tau_p \cdot [p] = p$, where $[e] \in E$ and $[p] \in V$ denote the representatives of $e$ and $p$, taking $\gamma_e = 1$ and $\tau_v = 1$ if $e \in E$ and $v \in V$ are already representatives. Finally, for each $e \in E$, pick $e^s,e^t \in X^1$ such that $s(e^s), t(e^t) \in V$ and $s(e^s) = [s(e)]$, $t(e^t) = [t(e)]$. For each $e \in E$ and $v \in V$ define
		\begin{align*}
		\mathcal{S}_e \colon B \rtimes G_e &\to B \rtimes G_{s(e^s)} \\
			b \rtimes g &\mapsto (\gamma_{e^s} \cdot b) \rtimes (\gamma_{e^s} g \gamma_{e^s}^{-1})		
		\end{align*}
		and also
		\begin{align*}
			\mathcal{T}_e \colon B \rtimes G_e &\to B \rtimes G_{t(e^t)} \\
			b \rtimes g &\mapsto (\gamma_{e^t} \cdot b) \rtimes (\gamma_{e^t} g \gamma_{e^t}^{-1})		
		\end{align*}
	\end{cons}
	
	Let us mention an example of how to take those representatives:
	
	\begin{ex}[Cayley graph]\label{ex:cayley}
		Consider the action of the free group $F(S)$ over its Cayley graph $\text{Cay}(F(S),S)$, whose vertices are elements of $G$ and an oriented edge is given by $(g,s) \colon g \to gs$ for each $g \in F(S)$ and $s \in S$. The action is given by left translation $k \cdot (g,s) = (kg,s)$. Note that every vertex and edge stabilizer is trivial so we obtain canonical choices for representatives. Indeed, there is only one vertex orbit so we can take $V = \{1\}$ and one edge orbit for each $s \in S$, so we can take $E = \{(1,s): s \in S\}$. Moreover, for each edge $(g,s)$ pick $\gamma_{(g,s)} = g^{-1}$ and for each $p \in G$ pick $\tau_p = p^{-1}$. Finally, for $e = (1,s) \in E$ one can pick $e^s = (1,s)$ and $e^t = (s^{-1},s)$.
	\end{ex}
	
	\begin{rmk}\label{rmk:maps-between-orbits}
		Using the representatives of Construction \ref{cons:quotient-representatives} and Lemma \ref{lem:matrix-decomposition}, the composition
		\[
		s_{\bullet} \colon \bigoplus_{e \in E}M_{G \cdot e}(B \rtimes G_e) \cong B^{(X^1)} \rtimes G \xrightarrow{s_{\#}} M_{X^1}\left(\bigoplus_{v \in V} M_{G \cdot v}(B \rtimes G_v) \right)
		\]
		maps, for each $e \in E$, $b \in B$ and $g \in G_e$
		\[
		\epsilon_{e^s,e^s} b \rtimes g \mapsto \epsilon_{e^s,e^s}\left(\epsilon_{s(e^s),s(e^s)} [(\gamma_{e^s} \cdot b) \rtimes (\gamma_{e^s} g \gamma_{e^s}^{-1})]\right).
		\]
		The analogous $t_{\bullet}$ arises from $t_{\#}$. Furthermore, the assignment 
		\[
		\bigoplus_{v \in V} M_{G \cdot v}(B \rtimes G_v) \cong B^{(X^0)} \rtimes G \xrightarrow{d \rtimes G} M_{X^0}(B \rtimes G)
		\]
		maps, for each $v \in V$, $b \in B$ and $G_v$
		\[
		\epsilon_{v,v} b \rtimes g \mapsto \epsilon_{v,v} b \rtimes G.
		\]
	\end{rmk}
	
	The following result is the algebraic analogue of \cite{pimsner1986kk}*{Theorem 18}:
	
	\begin{thm}\label{thm:long-exact-seq-KH}
		For any $G$-algebra $B$, there is a long exact sequence
		\[
		\cdots \to \bigoplus_{e \in E} KH_n(B \rtimes G_{e}) \xrightarrow{d_n} \bigoplus_{v \in V} KH_n(B \rtimes G_{v}) \xrightarrow{j_n} KH_n(B \rtimes G) \to \cdots
		\]
		where for each $e \in E$ the boundary maps are given by
		\[
		d_n|_e = \text{inc}_{t(e^t)} \circ KH_n(\mathcal{T}_e) - \text{inc}_{s(e^s)} \circ KH_n(\mathcal{S}_e)
		\]
		and, for each $v \in V$, we have $j_n|_v \colon KH_n(B \rtimes G_v) \xrightarrow{KH_n(\text{inc}_v)} KH_n(B \rtimes G)$.
	\end{thm}
	
	\begin{proof}
		According to Corollary \ref{coro:triangle-with-coeffs} and Lemma \ref{lem:matrix-decomposition}, there is a distinguished triangle in $kk$
		\[
		\bigoplus_{e \in E}M_{G \cdot e}(B \rtimes G_e) \to 	\bigoplus_{v \in V} M_{G \cdot v}(B \rtimes G_v)  \to B \rtimes G.
		\]
		Since $KH$ is represented by $\ell$ in $kk$ and preserves direct sums, we obtain a long exact sequence
		\[
\cdots \to \bigoplus_{e \in E} KH_n(M_{G \cdot e} (B \rtimes G_{e})) \to \bigoplus_{v \in V} KH_n(M_{G \cdot v}(B \rtimes G_{v}))\to KH_n(B \rtimes G) \to \cdots
\]
		The maps of the long exact sequence above are the image under $KH$-functor of $[t_{\bullet}] - [s_{\bullet}]$ from Remark \ref{rmk:maps-between-orbits}. Since $KH$ is a matricially stable functor, we can compose with any corner inclusion $B \rtimes G_e \to M_{G \cdot e}(B \rtimes G_e)$ and $B \rtimes G_v \to M_{G \cdot v}(B \rtimes G_v)$ since all induce the same morphism upon applying $KH$. For each $e \in E$ pick the corner inclusion $1 \mapsto \epsilon_{e^s,e^s}$ for the map associated to $s_{\bullet}$ and the corner inclusion $1 \mapsto \epsilon_{e^t,e^t}$ for the map associated to $t_{\bullet}$. Remark \ref{rmk:maps-between-orbits} shows precisely that the arising map
		\[
		\bigoplus_{e \in E} KH_n(B \rtimes G_{e}) \to \bigoplus_{v \in V} KH_n(B \rtimes G_{v}) 
		\]
		is given by $d_n$ and the map
		\[
		 \bigoplus_{v \in V} KH_n(B \rtimes G_{v}) \to B \rtimes G
		\]
		coincides with the image under $KH_n$ of the inclusion $B \rtimes G_v \to B \rtimes G$.
	\end{proof}
	
	As an application of the previous long exact sequence, we get a generalization of the fundamental theorem of homotopy $K$-theory:
	
	\begin{coro}\label{coro:cayley}
		Let $S$ be a set, $F(S)$ the free group on $S$ and $B$ an $\ell$-algebra. We have that
		\[
		KH_n(B[F(S)]) \cong KH_n(B) \oplus \bigoplus_{s \in S} KH_{n-1}(B).
		\]
	\end{coro}

	\begin{proof}
		Consider the representatives of Example \ref{ex:cayley}. Regarding $B$ as a trivial $F(S)$-algebra, we can apply Theorem \ref{thm:long-exact-seq-KH} to get a long exact sequence
		\[
		\cdots \to \bigoplus_{s \in S} KH_n(B) \xrightarrow{d_n} KH_n(B) \xrightarrow{j_n} KH_n(B[F(S)]) \to \cdots 
		\]
		We now prove that $d_n = 0$ for every $n \in \N$. Indeed, for each $s \in S$, we have that the maps $\mathcal{S}_{(1,s)},\mathcal{T}_{(1,s)} \colon B \to B$ from Construction \ref{cons:quotient-representatives} coincide, since the $F(S)$-action in $B$ is trivial. Therefore,
		\[
		d_n|_{(1,s)}= KH_n(\mathcal{T}_{(1,s)}) - KH_n(\mathcal{S}_{(1,s)}) = 0.
		\]
		As a consequence, we obtain for each $n \in \N$ short exact sequences
		\[
		0 \to KH_n(B) \xrightarrow{j_n} KH_n(B[F(S)]) \xrightarrow{\partial_n} KH_{n-1}(B) \to 0.
		\]
		Moreover, this short exact sequence splits since $j_n$ is the image under $KH_n$ of the canonical $\ell$-algebra inclusion $B \to B[F(S)]$, that admits a left inverse given by $b \cdot g \mapsto b \in B$, for each $b \in B$ and $g \in G$. As a consequence, we obtain the desired decomposition
		\[
		KH_n(B[F(S)]) \cong KH_n(B) \oplus \bigoplus_{s \in S} KH_{n-1}(B).
		\]
	\end{proof}

	\section{Discretization and group(oid) homology} \label{sec:disc}

The goal of this section is to highlight how our work is framed within the discretization problem, which is concerned with computing homological invariants associated to ample groupoids. Recall that an ample groupoid is an étale groupoid whose unit space is locally compact, Hausdorff and totally disconnected.

\begin{ex}
	If $G$ is a group acting on a generalized Boolean space $X$, its \emph{transformation groupoid} $G \ltimes X$ is an ample groupoid whose space of arrows is given by $G \times X$ and its space of objects is $X$. Moreover, the domain and range are the projection onto $X$ and the $G$-action, respectively, and the composition is given by $(g,h \cdot x) \cdot (h,x) = (g,x)$, for each $g,h \in G$ and $x \in X$.
\end{ex} 

Given an ample groupoid $G$, we denote by $\cA(G)$ its Steinberg algebra \cite{steinberg2010groupoid} over $\ell$, which as an $\ell$-module coincides with $\cc(G)$ and is equipped with a convolution product.

\begin{ex}
	If $G$ is a group, then $\cA(G) = \ell[G]$. Moreover, if $G$ acts on a generalized Boolean space $X$ then $\cA(G \ltimes X)$ is generated, as an $\ell$-module, by $\chi_{\{g\} \times U}$, where $U \subseteq X$ ranges over compact open subspaces; and there is an $\ell$-algebra isomorphism
	\begin{align*}
	\cA(G \ltimes X) \cong \cc(X) \rtimes G \\
	\chi_{\{g\} \times U} \mapsto \chi_{g \cdot U} \rtimes g.
	\end{align*}
\end{ex}

 A (left) $G$-space is a space $Z$ together with an anchor map $\rho \colon Z \to \Gu$ and a multiplication map $G {}_d \times_\rho Z \to Z$. We say that $Z$ is étale if $\rho$ is a local homeomorphism. Moreover, If $H$ is another ample groupoid, a $(G,H)$-bispace is a left $G$-space and right $H$-space with compatible actions.
 
 \begin{ex}
 	If a group $G$ acts on a generalized Boolean space $X$, a $(G \ltimes X)$-space is a $G$-space $Z$ together with a $G$-equivariant map $Z \to X$.
 \end{ex}
 
 Given $G$,$H$ to ample groupoids, an \emph{étale correspondence} $\Omega \colon G \to H$ is a $(G,H)$-bispace such that the right $H$-action is free, proper and étale (see \cite{antunes2021bicategory}). Moreover, we say that $\Omega$ is \emph{proper} if the induced map $\Omega/H \to G^{(0)}$ is proper.

\subsection{Discretization correspondence}

In this section we construct the \emph{discretization correspondence} $\Omega$ for a group acting on an oriented tree, inspired by the work in \cite{li2026discretisation} and \cite{cortinas2026discretisation} for the action of inverse semigroups in locally finite weak semilattices. The route is to prove that some homological invariants, that are functorial in correspondences, map the correspondence $\Omega$ to an equivalence.

\begin{cons}
	Consider the correspondence space
	\[
	\Omega(G\curvearrowright X) \defeq \bigsqcup_{p \in X^0}\{(g,e) \in G \ltimes \overline{X^1} : g \cdot e \in X^{1}_p \cup \{\infty\}\}.
	\]
	We denote by $(p,g,e)$ an element $(g,e) \in \Omega$ lying in $p$-coordinate. Equip $\Omega$ with a left $(G \ltimes X^0)$-action whose anchor map is $\rho \colon \Omega \to X^0$ given by $(p,g,e) \mapsto p$ and the action implemented by $(\alpha,p) \cdot (p,g,e) \defeq (\alpha p, \alpha g, e)$. Equip $\Omega$ with a right $(G \ltimes \overline{X^1})$-action whose anchor map is $\tau \colon \Omega \to \overline{X^1}$ given by $(p,g,e) \mapsto e$ and the action implemented by $(p,g,e) \cdot (\beta,f) = (p,g\beta, f)$, whenever $\beta f = e$. 
\end{cons}

Whenever there is no ambiguity, we will simply write $\Omega = \Omega(G \curvearrowright X)$.

\begin{rmk}
	The space $\Omega$ is a proper étale $(G \ltimes X^0,G \ltimes \overline{X^1})$-correspondence and $\cc(\Omega)$ is an $(\cA(G \ltimes X^0),\cA(G \ltimes \overline{X^1}))$-bimodule.
\end{rmk}

According to \cite{cortinas2026discretisation}*{Definition 3.3}, we say that \emph{discretization holds} for a homological invariant $\mathcal{H}$ defined in the category of ample groupoids and groupoid correspondences if $\mathcal{H}(\Omega)$ is an equivalence. The remaining part of the article shows that some homological invariants satisfy discretization. We will first proceed to illustrate how our work of the previous sections means that $KH$ (among other homological invariants) satisfies discretization.

\begin{rmk}
	To show that $\Omega$ induces an isomorphism in $K$-theory it suffices to show that the functor between essential right-modules categories
	\[
	\cA(G \ltimes X^0)\text{-Mod} \xrightarrow{-\otimes_{\cA(G \ltimes X^0)}\cc(\Omega)} \cA(G \ltimes \overline{X^1})\text{-Mod}
	\] 
	induces an isomorphism in $K$-theory. 
\end{rmk}

\begin{rmk}\label{rmk:thetaG}
	Let $\theta_G \colon \cA(G \ltimes X^0) \to M_{X^0}\cA(G \ltimes \overline{X^1})$ be the $\ell$-algebra map determined by $\chi_{(g,p)} \mapsto \epsilon_{gp,p}\chi_{(g,X^1_p \sqcup \{\infty\})}$, analogous to the one from \cite{cortinas2026discretisation}*{Section 3.2}. Then there is a commutative square
	\[\begin{tikzcd}
		{\ell^{(X^0)} \rtimes G} & {M_{X^0}\cc(\overline{X^1}) \rtimes G} \\
		{\cA(G \ltimes X^0)} & {M_{X^0} \cA(G \ltimes \overline{X^1})}
		\arrow["{\theta \rtimes G}", from=1-1, to=1-2]
		\arrow["\cong"', from=1-1, to=2-1]
		\arrow["\cong", from=1-2, to=2-2]
		\arrow["{\theta_G}"', from=2-1, to=2-2]
	\end{tikzcd}\]
	where $\theta$ is the map \ref{map:theta}. In particular, $\theta_G$ is a $kk$-equivalence.
\end{rmk}

We will now show, following \cite{cortinas2026discretisation}*{Section 3.2},  that the functor $-\otimes \cc(\Omega)$ is equivalent to the functor induced by extension of scalars along $\theta_G$. This implies that the discretization conjecture for $KH$ follows from the assertion that $\theta_G$ is a $kk$-equivalence. 

\begin{rmk}\label{rmk:M_XA-modules}
	If $M$ is any essential $(M_{X^0}\cA(G \ltimes \overline{X^1}),\cA(G \ltimes \overline{X^1}))$-bimodule, the map $\theta_G \colon  \cA(G \ltimes X^0) \to M_{X^0}\cA(G \ltimes \overline{X^1})$ induces an $(\cA(G \ltimes X^0),\cA(G \ltimes \overline{X^1}))$-bimodule structure over $M$ such that
	\[
	(M_{X^0}\cA(G \ltimes \overline{X^1}) \otimes M \cong M
	\]
	is an $(\cA(G \ltimes X^0),\cA(G \ltimes \overline{X^1}))$-bimodule isomorphism. In particular, this applies to $\cA(G \ltimes \overline{X^1})^{(X^0)}.$
\end{rmk}

\begin{rmk}
	Denoting $\Omega_p = \rho^{-1}(p)$ we have that
	\[
	\cc(\Omega_p) = \text{span}_{\ell} \langle \chi_{{g,U}} : g\cdot U \subseteq X^1_p \rangle \cong \chi_{\to p} \cA(G \ltimes \overline{X^1}),
	\]
	as right $\cA(G \ltimes \overline{X^1})$-modules. Under this identification, we have that
	\[
	\cc(\Omega) \cong \bigoplus_{p \in X^0} \cc(\Omega_p) \cong \bigoplus_{p \in X^0} \chi_{\to p} \cA(G \ltimes \overline{X^1})
	\]
	 is an $( \cA(G \ltimes X^0),\cA(G \ltimes \overline{X^1}))$-linear isomorphism. In particular, there is an inclusion
	\[
	\cc(\Omega) \hookrightarrow \cA(G \ltimes \overline{X^1})^{(X^0)}
	\]
\end{rmk}

The proof of Cortiñas and Li in \cite{cortinas2026discretisation} directly adapts to our setup:

\begin{lem}[\cite{cortinas2026discretisation}*{Lemma 3.8}] \label{lem:cc(Omega)}
	The inclusion $\cc(\Omega) \hookrightarrow \cA(G \ltimes \overline{X^1})^{(X^0)}$ induces a natural isomorphism
	\[
	- \otimes \cc(\Omega) \cong - \otimes_{ \theta_G} \cA(G \ltimes \overline{X^1})^{(X^0)}
	\]
	of functors $ \cA(G \ltimes X^0) \text{-mod} \to \cA(G \ltimes \overline{X^1}) \text{-mod}$.
	\qed
\end{lem}

\begin{rmk}
	Because $\cA(G \ltimes \overline{X^1})$ has local units, the bimodule $\cA(G \ltimes \overline{X^1})^{(X^0)}$ implements an equivalence of categories
	\[
	M_{X^0}\cA(G \ltimes \overline{X^1}) \text{-Mod} \xrightarrow{- \otimes \cA(G \ltimes \overline{X^1})^{(X^0)}} \cA(G \ltimes \overline{X^1}) \text{-Mod}
	\] 
	whose inverse is the extension of scalars along any corner inclusion.
\end{rmk}

\begin{coro}[\cite{cortinas2026discretisation}*{Corollary 3.9}]\label{coro:disc=teta}
	Up to natural isomorphism, there is a commutative triangle
	\[\begin{tikzcd}
		{\cA(G \ltimes X^0) \text{-Mod}} && {\cA(G \ltimes \overline{X^1}) \text{-Mod}} \\
		& {M_{X^0}\cA(G \ltimes \overline{X^1}) \text{-Mod}}
		\arrow["{-\otimes_{\tau} \cc(\Omega)}", from=1-1, to=1-3]
		\arrow["{-\otimes_{\theta_G}M_{X^0}\cA(G \ltimes \overline{X^1}) }"', from=1-1, to=2-2]
		\arrow["\simeq","{- \otimes \cA(G \ltimes \overline{X^1})^{(X^0)}}"', from=2-2, to=1-3]
	\end{tikzcd}\]
\end{coro}

\begin{proof}
	Remark \ref{rmk:M_XA-modules} says there is a $(\cA(G \ltimes X^0),\cA(G \ltimes \overline{X^1}))$-bimodule isomorphism
	\[
	M_{X^0}\cA(G \ltimes \overline{X^1}) \otimes \cA(G \ltimes \overline{X^1})^{(X^0)} \cong \cA(G \ltimes \overline{X^1})^{(X^0)}.
	\]
	This implies that the lower composition amounts, up to natural isomorphism, to the functor $- \otimes_{\theta_G} \cA(G \ltimes \overline{X^1})^{(X^0)}$. Finally, Lemma \ref{lem:cc(Omega)} precisely says that this functor is isomorphic to $- \otimes_{\tau} \cc(\Omega)$.
\end{proof}

We therefore get the desired conclusion:

\begin{thm}
	Homotopy $K$-theory satisfies discretization for a group acting on an oriented tree.
\end{thm}

\begin{proof}
	Remark \ref{rmk:thetaG} identifies the map $\theta_G$ with the crossed product $\theta \rtimes G$. Theorem \ref{thm:main} shows that this map is a $kk$-equivalence and therefore induces an isomorphism in $KH$ which, according to Corollary \ref{coro:disc=teta}, implies that $KH$ maps $\Omega$ to an equivalence. 
\end{proof}

\subsection{Application to homology}
Recall that, for an ample groupoid $G$, the groupoid homology $H^\bullet(G)$ can be computed from the simplicial structure of its nerve $G^{(\bullet)}$. More precisely, it is obtained as the homology of the chain complex $(\cc(G^{(n)}),\partial_n)_{n \in \N}$, where the boundary is given by the alternating sum $\partial_n = \sum_{i=0}^{n} (-1)^i (d_i)_*,$ and each $(d_i)_*$ is the homomorphism induced by the corresponding face (étale) map $d_i \colon G^{(n)} \to G^{(n-1)}$ of the nerve.
 
\begin{ex}
	If $G$ is a group then $H_{\bullet}(G)$ is the group homology.
\end{ex}

Consult \cite{li2025ample} for the basics of groupoid homology. We adapt the proof given in \cite{li2026discretisation} that groupoid homology satisfies discretization. As a consequence, we recover classical tools to compute the group homology of a group acting on a tree. The first step is to decompose the correspondence from the previous section into simpler pieces.

\begin{rmk}
	The \textit{topological discretization space} for $G \ltimes \overline{X^1}$ is the space
	\[
	\Omega^0 \defeq \bigsqcup_{p \in X^0} (X^1_p \cup \{\infty\}),
	\]
	equipped with a $G$-action via $g \cdot (p,e) \cdot (g \cdot p, g \cdot e)$. Furthermore, the projection $\Omega^0 \to X^0$ is a proper $G$-equivariant map that gives a $(G \ltimes X^0)$-space structure on $\Omega^0$.
\end{rmk}

\begin{rmk}
	The action correspondence, as in \cite{miller2024ample}*{Example 3.9}, $G \ltimes X^0 \to G \ltimes \Omega^0$ associated to $G \ltimes X^0 \curvearrowright X^0$ is a proper étale correspondence whose correspondence space is given by
	\[
	(G \ltimes X^0) \ltimes \Omega^0 \cong G \ltimes \Omega^0.
	\]
	The left anchor map $G \ltimes \Omega^0 \to X^0$ is given by $(g,p,e) \mapsto p$, with action determined by $(g,hp) \cdot (h,p,e) \defeq (gh,p,e)$. The right anchor map is given by the projection to $\Omega^0$ together with right translation in the groupoid $G \ltimes \Omega^0$.
\end{rmk}

\begin{rmk}
	The étale groupoid map $\rho \colon G \ltimes \Omega^0 \to G \ltimes \overline{X^1}$ given by $\rho(g,p,e) \defeq (g,e)$ induces a correspondence as in \cite{miller2024ample}*{Example 3.8} $G \ltimes \Omega^0 \to G \ltimes \overline{X^1}$ whose correspondence space identifies with
	\[
	\Omega^0 {}_{\rho} \times_{r} (G \ltimes \overline{X^1}) \cong \Omega.
	\]
	Under this identification, the left anchor map is $\Omega \to \Omega^0$ given by $(p,g,e) \mapsto (p,g \cdot e)$ and the action by $(h,p,g \cdot e) \cdot (p,g,e) \defeq (h \cdot p, hg, e)$. The right anchor map is the projection to $\overline{X^1}$ and the action is given by $(p,g,e) \cdot (h,h^{-1}e) \defeq (p,gh,h^{-1}e)$.
\end{rmk}

	We now obtain the following decomposition:

\begin{prop}
	The discretization correspondence $G \ltimes X^0 \xrightarrow{\Omega} G \ltimes \overline{X^1}$ factors as the composition of the action correspondence followed by the étale correspondence
	\[
	G \ltimes X^0 \xrightarrow{G \ltimes \Omega^0} G \ltimes \Omega^0 \xrightarrow{\Omega} G \ltimes \overline{X^1}.
	\]
\end{prop}

\begin{proof}
	It follows from the following $(G\ltimes X^0)$-$(G \ltimes \overline{X^1})$-equivariant homeomorphism between the total space of the composition and $\Omega$:
	\begin{align*}
		(G \ltimes \Omega^0) \underset{G \ltimes \Omega^0}{\times} \Omega &\xrightarrow{\cong} \Omega \\
		[(g,p,e),(q,h,f)] &\mapsto (g \cdot q,gh,f)
	\end{align*}
	whose inverse is given by $(p,g,e) \mapsto [(1,p,g \cdot e),(p,g,e)]$.
\end{proof}

Therefore, following \cite{miller2024ample}*{Example 3.8 and Example 3.9}:

\begin{coro}
	The map induced in homology $H(\Omega) \colon H_\bullet(G \ltimes X^0) \to H_\bullet(G \ltimes \overline{X^1})$ is given by the composition
	\[
	H_\bullet(G \ltimes X^0) \xrightarrow{H_{\bullet}(\tau^*)} H_\bullet(G \ltimes \Omega^0) \xrightarrow{H_{\bullet}(\rho_*)} H_\bullet(G \ltimes \overline{X^1}),
	\]
	where $\tau \colon G \ltimes \Omega^0 \to G \ltimes X^0$ is the proper map $(g,p,e) \mapsto (g,p)$.
\end{coro}

\begin{rmk}
	For any transformation groupoid we have that $(G \ltimes X)^{(n)} \cong G^n \times X$. Therefore, the map $\rho_*\tau^*$ from the previous corollary boils down to the map induced in homology by
	\begin{align*}
		\Phi_n \colon \cc((G \ltimes X^0)^{(n)}) &\to \cc((G \ltimes \overline{X^1})^{(n)}) \\
		\chi_{(g_1,\cdots,g_n,p)} &\mapsto \chi_{(g_1,\cdots ,g_n,X^1_p \cup \{\infty \})},
	\end{align*}
	where $(g_1,\cdots ,g_n,X^1_p \cup \infty)$ denotes $\{(g_1,\cdots, g_n,e): e \in X^1_p \cup \{\infty\}\}$, for each $(g_1,\cdots,g_n,p) \in G^n \times X^0$. Note that $\Phi_n$ is the same map as in \cite{li2026discretisation}*{Theorem 4.10}.
\end{rmk}

The proof of the main theorem of this section now differs from the strategy of \cite{li2026discretisation}*{Theorem 4.10}, as it relies heavily on the geometry of the tree.

\begin{thm}\label{thm:disc-homology}
	The map $\Phi_n \colon \cc((G \ltimes X^0)^{(n)}) \to \cc((G \ltimes \overline{X^1})^{(n)})$ is an isomorphism for every $n \geq 0$. In particular, the discretization correspondence induces an isomorphism
	\[
	H_*(\Omega) \colon H_*(G \ltimes X^0) \xrightarrow{\cong} H_*(G \ltimes \overline{X^1}).
	\]
\end{thm}

\begin{proof}
	To show surjectivity it suffices to check that for any $g_1,\cdots g_n \in G$, $e \in X^1$ and $p \in X^0$ the elements $\chi_{(g_1,\cdots,g_n,e)}$ and $\chi_{(g_1,\cdots,g_n,X^1_p \cup \{\infty\})}$ are in the image of $\Phi_n$. The latter is the image of $\chi_{(g_1,\cdots,g_n,p)}$ by definition. For any $e \in X^1$, Lemma \ref{lem:source-target-decom} implies that
	\[
	\chi_{(g_1,\cdots,g_n,e)} = \chi_{(g_1,\cdots,g_n,X^1_{t(e) \cup \{\infty\}})} - \chi_{(g_1,\cdots,g_n,X^1_{s(e)} \cup \{\infty\} )},
	\]
	and therefore also lies in the image of $\Phi_n$. Let us show injectivity. For that, suppose there exists $F \subseteq X^0$ a finite subset, and $a_p \neq 0$, $(g_1^p,\cdots,g_n^p) \in G^n$ for each $p \in F$ such that
	\[
	\sum_{p \in F} a_p \chi_{(g^p_1,\cdots,g_n^p,X^1_p\cup\{\infty\})} = 0.
	\]
	We will show that this contradicts $a_p \neq 0$ for every $p \in F$. Evaluating at $\infty$ gives 
	\[
	\sum_{p \in X^0} a_p = 0.
	\]
	If $F = \emptyset$ or $F$ has only one element then we are done. Now suppose that $F$ is a finite subset of at least $2$ elements. Because $F$ is finite, we can choose $p_0,p_1 \in F$ such that the distance between them is the greatest distance between vertices of $F$. Set $e = |p_1|(p_0)$ and note that, since $[p_0,p_1]$ is the largest geodesic between vertices of $F$, for any $q \in F$, $q \neq p_0$, the geodesic $[q,p_0]$ must contain $e$. Now consider the two cases: $t(e) = p_0$ or $s(e) = p_0$. In the first case, note that for any $q \in F$ with $q \neq p_0$ we have that $e \notin X^1_q$ because $e$ is the last step of the geodesic $[q,p_0]$ and $e$ points to $p_0$. This means that
	\[
	0 = (\sum_{p \in F} a_p \chi_{(g^p_1,\cdots,g_n^p,X^1_p\cup\{\infty\})})(g_1,\cdots,g_n, e) = a_{p_0},
	\]
	which is a contradiction. Otherwise, suppose that $s(e) = p_0$. Therefore, by the same argument this means that for any $q \in F$, $q \neq p_0$ we have that $e \in X^1_{q}$ and therefore evaluating at the same element gives
	\[
	0 = (\sum_{p \in F} a_p \chi_{(g^p_1,\cdots,g_n^p,X^1_p\cup\{\infty\})})(g_1,\cdots,g_n, e) = \sum_{q \in F, q \neq p_0} a_q.
	\]
	Therefore, this also implies that $a_{p_0} = 0$, which again is a contradiction. This shows that the map is an isomorphism and, using the description of the map in homology, concludes the proof.
\end{proof}

\begin{coro}
	There is a short exact sequence of chain complexes
	\[
	\cc((G \rtimes X^1)^\bullet) \xrightarrow{t_* - s_*} \cc((G \rtimes X^0)^\bullet) \xrightarrow{r} \ell[G^\bullet]
	\]
	where $t_*,s_*$ are induced by source and target and $r$ is determined by $\chi_{(g_1,\cdots,g_n,p)} \mapsto \chi_{(g_1,\cdots, g_n)}$.
\end{coro}

\begin{proof}
	The open-closed $G$-invariant decomposition $G \rtimes X^1 \hookrightarrow G \rtimes \overline{X^1} \hookleftarrow G \times \{\infty\}$ induces a short exact sequence
	\[
	\cc((G \rtimes X^1)^\bullet) \xrightarrow{i} \cc((G \rtimes X^0)^\bullet) \xrightarrow{\text{ev}_{\infty}} \ell[G^\bullet].
	\]
	Moreover, composing with the inverse of the isomorphism in Theorem \ref{thm:disc-homology} determines a map $\cc((G \rtimes X^1)^\bullet) \to \cc((G \rtimes X^0)^\bullet)$ that maps $\chi_{(g_1,\cdots, g_n,e)} \mapsto \chi_{(g_1,\cdots, g_n,t(e))} - \chi_{(g_1,\cdots, g_n,s(e))}$, which is precisely $t_* - s_*$. Finally, it is clear that the resulting map  $\cc((G \rtimes X^0)^\bullet) \to \ell[G^\bullet]$ maps $\chi_{(g_1,\cdots,g_n,p)} \mapsto \chi_{(g_1,\cdots, g_n)}$.
\end{proof}

\begin{rmk}
	If $G$ acts on a discrete space $X$, then there is an equivalence
	\[
	G \ltimes X \cong \bigsqcup_{[x] \in X/G} G_x.
	\]
	In particular, we have an isomorphism
	\[
	\bigoplus_{[x] \in X^0/G} H_*(G_x) \cong H_*(G \ltimes X).
	\]
\end{rmk} 

Therefore, we recover the classical long exact sequence of Serre \cite{Serre1980trees}*{Ch. 2, Prop. 13}:

\begin{coro}\label{coro:serre}
	If a group acts on an oriented tree, we have a long exact sequence in homology
	\[
	\cdots \to \bigoplus_{[x] \in X^1/G} H_n(G_x) \to \bigoplus_{[y] \in X^0/G} H_n(G_y) \to H_n(G) \to \cdots
	\]
\end{coro}
	
	\subsection{A common framework for discretization?} \label{subsec:common-framework}
	
	The main known results for discretization \cites{li2026discretisation,cortinas2026discretisation} deal exclusively with the family of inverse semigroups acting on locally finite weak semilattices. Despite how accurate our analogy may seem, it is not true that, in general, group actions on trees constitute a special case of inverse semigroup actions on locally finite weak semilattices, nor is the converse true. Nevertheless, the following is an example of a tree that can be built from a meet-semilattice:
	
	\begin{ex}\label{ex:integers}
		Let $\Z^* \defeq \Z \cup \{- \infty\}$ be the meet-semilattice of integers with minimum and consider $\mathcal{Z}$ the oriented tree given by
		\[
		\cdots \xrightarrow{e_{n-1}} n-1 \xrightarrow{e_n} n \xrightarrow{e_{n+1}} \cdots
		\]
		Denote by $\widehat{\Z^*}$ the space of characters of the semilattice with pointwise convergent topology.
	\end{ex}
	
	Let us check that, for the previous example, our discretization map recovers exactly Cortiñas-Li's \cite{cortinas2026discretisation}*{Section 3.2} discretization map $\theta_{CL}$ for a group acting in the semilattice $\Z^*$.
	
	\begin{prop}
		There is a homeomorphism of topological spaces
		\begin{align*}
			\Phi\colon \overline{\mathcal{Z}^1} &\to \widehat{\Z^*} \\
			e_n &\mapsto {\uparrow}n \\
			\infty &\mapsto \chi_{\Z}
		\end{align*}
		where $\widehat{\Z^*}$ denotes the space of characters of the semilattice.
	\end{prop}
	
	\begin{proof}
		It is straightforward to see that in the meet-semilattice $\Z^*$ the non-zero characters that vanish in $-\infty$ coincide with the up-sets $\uparrow n$, for each $n \in \N$, together with $\chi_{\Z}$, for $\Z \subseteq \Z^*$. This says that $\Phi$ is a bijective function. In the space $\widehat{\Z^*}$, for each $n \in \Z$, the basic open sets are of the form
		\begin{align*}
			\widehat{\Z^*}(n) &= \{\chi \in  \widehat{\Z^*} : \chi(n) =1\} = \{{\uparrow}{k} \in \widehat{\Z^*} : k \leq n\} \cup \{\chi_{\Z}\} \\
			\widehat{\Z_0^*}(n) &= \{\chi \in  \widehat{\Z^*} : \chi(n) =0\} = \{{\uparrow}{k} \in \widehat{\Z^*} : k > n\}.   
		\end{align*}
		This implies that $\{\uparrow n\} = \widehat{\Z^*}(n) \cap \widehat{\Z_0^*}(n-1)$ is open for every $n \in \Z$. Furthermore, for each $n \in \Z$, the subbasic open sets correspond via $\Phi$ with
		\[
		\Phi(\downarrow n \cup \{\infty\}) = \{\uparrow k \in \widehat{\Z^*} : k \leq n\} \cup \{\chi_{\Z}\} = \widehat{\Z^*}(n).
		\]
		Finally, $\Phi$ is a bijection that corresponds subbasic open sets and therefore a homeomorphism. 
	\end{proof}
	
	Note that an order-preserving group action over the meet-semilattice of integers with minimum is precisely the same as an oriented group action on the oriented tree of integers.
	
	\begin{coro}
		For any group $G$ acting on $\mathcal{Z}$, the $G$-algebra map $\theta \colon \ell^(\Z) \to M_{\Z}(\cc(\overline{\mathcal{Z}^1}))$ corresponds via the previous homeomorphism with the $G$-algebra map
		\begin{align*}
			\theta_{CL} \colon \ell^{(\Z)} &\to M_{\Z}(\cc(\widehat{\Z^*})) \\
			\epsilon_n &\mapsto \epsilon_{n,n}\chi_{\widehat{\Z^*}(n)}
		\end{align*} 
	\end{coro}
	
	The latter example leaves us a natural open question:
	
	\begin{quest*}
		Is there a suitable class of ample groupoids containing 
		\begin{itemize}
			\item groups acting on trees;
			\item inverse semigroups acting on locally finite weak semilattices;
		\end{itemize} 
		with a common discretization correspondence?
		\end{quest*}
	
	\appendix
	
	\section{Corner inclusions in \topdf{$kk^G$}{kkG}-theory} \label{ap:corner-inclusion}
	
	In any non-trivial case there are no $G$-equivariant maps $* \to G$. Therefore, the idea in \cite{ellis2014equivariant} is to define the corner inclusion $B \to M_GB$ in $kk^G$ by means of a zig-zag of algebra maps induced by $G$-equivariant maps
	\[
	A \rightarrow M_{G \sqcup \{*\}} \leftarrow M_G A
	\]
	
	In this appendix we construct representatives for the corner inclusions in the case where the $G$-algebra $B$ is built from suitable $G$-sets. As an application, we prove an equivariant version of  \cite{cortinas2021algebraic}*{Proposition 3.12} which is used all along throughout the article.
	
		\begin{cons}\label{cons:iota-j}
		Let $X,T$ be $G$-sets, let $\{A_p\}_{p \in X}$ be a family of $\ell$-algebras equipped
		with isomorphisms $g \colon A_p \to A_{g\cdot p}$ satisfying $(gh) = g\circ h$ and consider
		$A \defeq \bigoplus_{p \in X} A_p$, as a $G$-algebra. For a $G$-equivariant map
		$j \colon X \to T$ let
		\begin{align*}
			\iota_j \colon A &\to M_T(A) \\
			(a_p)_{p \in X} &\mapsto \sum_{p \in X} \epsilon_{j(p),j(p)}a_p 
		\end{align*}
	\end{cons}
	
	\begin{prop}\label{prop:iota-j-k}
		If $j,k \colon X \to T$ are two $G$-equivariant maps, then $[\iota_j] = [\iota_k]$ in
		$kk^G\big(A, M_T(A)\big)$.
	\end{prop}
	
	\begin{proof}
		For each $p \in X$ with $j(p) \neq k(p)$ consider 
		\[
		u_p(t) \defeq E_{k(p),j(p)}(t)E_{j(p),k(p)}(-t)E_{k(p),j(p)}(t) \in \Gamma_T[t]
		\]
		a homotopy matrix between the identity and $\begin{pmatrix}
			0 & 1 \\
			-1 & 0 
		\end{pmatrix}$ in the block $\{j(p),k(p)\}$. Furthermore, consider the $\ell$-algebra map $h_p \colon A_p \to M_T(A_p)[t]$ defined for each $a \in A_p$ by
		\[
		h_p(a) \defeq u_p(t)\,\big(\epsilon_{j(p),j(p)}a\big)\,u_p(t)^{-1}.
		\]
		For those $p$ with $j(p) = k(p)$ set instead $h_p \defeq \mathrm{inc}_{j(p)}$, the corner
		inclusion $A_p \to M_T(A_p)$ viewed as a constant polynomial. In either case
		\[
		\mathrm{ev}_0 \circ h_p = \mathrm{inc}_{j(p)} \qquad
		\mathrm{ev}_1 \circ h_p = \mathrm{inc}_{k(p)},
		\]
		and, for every $g \in G$ and $a \in A_p$, $g \cdot h_p(a) = h_{g\cdot p}(g\cdot a)$,
		using $g\cdot u_p(t) = u_{g\cdot p}(t)$ and the equivariance of $j$. The $h_p$ assemble into a $G$-algebra morphism
		\[
		h \colon A = \bigoplus_{p \in X} A_p \xrightarrow{\ \bigoplus_p h_p\ }
		\bigoplus_{p \in X} M_T(A_p)[t] \cong M_T(A)[t],
		\]
		given on $a \in A_p$ by $h(a) = h_p(a)$. It satisfies $\mathrm{ev}_0 \circ h = \iota_j$ and
		$\mathrm{ev}_1 \circ h = \iota_k$.	Thus $h$ is a homotopy of morphisms of $G$-algebras between $\iota_j$ and $\iota_k$, and
		$[\iota_j] = [\iota_k]$ by homotopy invariance of $kk^G$.
	\end{proof}
	
	\begin{coro} \label{coro:corner-inclusions-kkG}
		Let $X,T$ be $G$-sets and $j \colon X \to T$ a $G$-equivariant map. Then $[\iota_j]$ is the class of the corner inclusion in $kk^G(A,M_T(A))$.
	\end{coro}	
	
	\begin{proof}
		Consider $\widehat{j} \colon X \xrightarrow{j} T \hookrightarrow T \sqcup \{*\}$ and $k \colon X \to T \sqcup \{*\}$ the $G$-equivariant map that is constantly the point. From the previous proposition, we have that $[\iota_{\widehat{j}}] = [\iota_k]$. Note that the corner inclusion is given by the zig-zag
		\[
		A \xrightarrow{\iota_k} M_{T \sqcup \{*\}}(A) \hookleftarrow M_T(A).
		\]
		Also, note that the map $\iota_{\widehat{j}} \colon A \to M_{T \sqcup \{*\}}(A)$ coincides with
		\[
		A\xrightarrow{\iota_j} M_{T}(A) \hookrightarrow M_{T \sqcup \{*\}}(A),
		\]
		which concludes that $[\iota_j]$ is the class of the corner inclusion.
	\end{proof}

	\begin{lem}\label{lem:diagonal-inclusion}
		Let $X$ be a $G$-set and $\ell$ be a commutative unital ring. The class of the diagonal inclusion
		\begin{align*}
			d \colon \ell^{(X)} &\to M_X \ell^{(X)} \\
			e_p &\mapsto \epsilon_{p,p} \epsilon_p 
		\end{align*}
		in $kk^G(\ell^{(X)},M_X \ell^{(X)})$ is the same as that of the corner inclusion.
	\end{lem}
	\begin{proof}
		It follows from Corollary \ref{coro:corner-inclusions-kkG} applied to $A_p = \ell$ with the trivial $G$-action and $d = \iota_{\text{id}_X}$.
	\end{proof}
	
	We include a proof of the following statement that extends a known result for non-equivariant algebraic $kk$-theory and it constitutes a key tool to define the $kk^G$-inverse of the map \ref{map:theta}. We highlight that the non-equivariant proof of this result adapts readily using Construction \ref{cons:iota-j}. 
	
		\begin{thm} \label{thm:montero}
		Let $X$ be a $G$-set and $\{E_p\}_{p \in X}$ a family of sets equipped with maps $g \colon E_p \to E_{g\cdot p}$ satisfying $(g h) = g \circ h$. Then the corner inclusions $\ell \hookrightarrow M_{E_p \sqcup \{p\}}$ mapping $1 \to \epsilon_{p,p}$ induce a $kk^G$-equivalence
		\[
			\iota \colon \ell^{(X)}  \hookrightarrow \bigoplus_{p \in X} M_{E_p \sqcup \{p\}} , \: \: \:\:\:\:\: \epsilon_p  \mapsto \epsilon_p\epsilon_{p,p} 
		\]
	\end{thm}
	
	\begin{proof}
		We adapt \cite{cortinas2021algebraic}*{Proposition 3.12} into the $G$-equivariant setup. Consider the $G$-set
		\[
		T  \defeq \bigsqcup_{p \in X} E_{p} \sqcup \{p\}
		\]
		and let $j \colon X \to T$ be the $G$-map given by $j(p) = p$ and $k(p) = *$ for each $p \in X$. Consider the $G$-algebra map given for each $\alpha,\beta \in E_p \sqcup \{p\}$ by
		\[
			\text{inc} \colon \bigoplus_{p \in X} M_{E_p \sqcup \{p\}} \to M_T(\ell^{(X)}), \: \: \:\:\:\:\: 	\epsilon_p\epsilon_{\alpha,\beta} \mapsto  \epsilon_{\alpha,\beta}\epsilon_p
		\]
		Note that the following composition coincides with $\iota_j$, as in Construction \ref{cons:iota-j}:
		\[
		\ell^{(X)} \xrightarrow{\iota} \bigoplus_{p \in X} M_{E_p \sqcup \{p\}} \xrightarrow{\text{inc}} M_T(\ell^{(X)}).
		\]
		Corollary \ref{coro:corner-inclusions-kkG} tells us that $[\text{inc} \circ \iota] = [\iota_j]$ is a $kk^G$-equivalence and therefore $\text{inc}$ is a split-epimorphism in $kk^G$. It suffices to show that it is a split-monomorphism to conclude that $\iota$ is a $kk^G$-equivalence. Let $\sigma_p \colon T \times (E_p \sqcup \{p\}) \to T \times (E_p \sqcup \{p\})$ be the involution that interchanges the elements $(\alpha,p)$ and $(p,\alpha)$, for $\alpha \in E_p \sqcup \{p\}$, and fixes everything else. Note that this is well defined because $(p,p)$ is fixed and $(\alpha,p) \neq (p,\alpha)$ for any $p \neq \alpha$. This bijection induces $\ell$-algebra isomorphisms $M_{\sigma_p} \colon M_{T \times (E_p \sqcup \{p\})} \xrightarrow{\cong}  M_{T \times (E_p \sqcup \{p\})}$ that assemble into an $\ell$-algebra isomorphism denoted by $\sigma$:
		\[
		\sigma \colon \bigoplus_{p \in X} M_{T \times (E_p \sqcup \{p\})} \xrightarrow{\cong} \bigoplus_{p \in X} M_{T \times (E_p \sqcup \{p\})}. 
		\]
		The involutions are compatible with the $G$-action in the sense that $
		g \circ \sigma_p = \sigma_{gp} \circ g$, which means that $\sigma$ is a $G$-algebra isomorphism. Consider the following commutative diagram
		\[\begin{tikzcd}
			{\bigoplus_{p \in X} M_{E_p \sqcup \{p\}}} & {M_T(\bigoplus_{p \in X}M_{E_p \sqcup \{p\}})} & {\bigoplus_{p \in X} M_{T \times (E_p \sqcup \{p\})}} \\
			{M_T(\ell^{(X)})} & {M_T(\bigoplus_{p \in X}M_{E_p\sqcup\{p\}})} & {\bigoplus_{p \in X} M_{T \times (E_p \sqcup \{p\})}}
			\arrow["{\iota_j}", from=1-1, to=1-2]
			\arrow["{\text{inc}}"', from=1-1, to=2-1]
			\arrow["\cong", from=1-2, to=1-3]
			\arrow["\sigma","\cong"', from=1-3, to=2-3]
			\arrow["{M_T(\iota)}"', from=2-1, to=2-2]
			\arrow["\cong"', from=2-2, to=2-3]
		\end{tikzcd}\]
		Since $\iota_j$ is a $kk^G$-equivalence, this means that the upper path is a $kk^G$-equivalence and therefore $\text{inc}$ is a split-monomorphism, concluding the proof.
	\end{proof}

\end{document}